\documentclass[a4paper, 12pt]{article}
\usepackage [a4paper,left=2cm,bottom=2.35cm,right=2cm,top=2.25cm]{geometry}
\usepackage[english]{babel}
\usepackage{amssymb}
\usepackage{amsmath,amsthm, dsfont}
\usepackage{subcaption}
\usepackage{comment}
\usepackage{tabularx,array}
\usepackage{graphicx, url}
\usepackage{enumitem} 
\usepackage{bm}
\usepackage{float}
\usepackage{bbm}
\usepackage[normalem]{ulem}
\usepackage{xcolor}
\usepackage{hyperref}
\usepackage{graphicx}
\usepackage{todonotes}
\usepackage{todonotes}
\usepackage{hyperref}
\usepackage{color,soul}
\usepackage{booktabs}
\hypersetup{colorlinks=true, linkcolor=blue,citecolor=gray}
\usepackage[nameinlink,capitalise]{cleveref}
\crefformat{equation}{#2(#1)#3}
\usepackage{autonum}
\numberwithin{equation}{section}

\newcommand{\FI}[1]{\textcolor{teal}{\textbf{FI:} #1}}
\newcommand{\FP}[1]{\textcolor{red}{\textbf{FP:} #1}}
\newcommand{\Elise}[1]{\textcolor{violet}{\textbf{Elise:} #1}}

\theoremstyle{plain}
\theoremstyle{plain}\newtheorem{assumption}{Assumption}
\crefname{assumption}{Assumption}{Assumptions}
\newtheorem{theorem}{Theorem}[section]
\newtheorem{lemma}[theorem]{Lemma}
\newtheorem{corollary}[theorem]{Corollary}
\newtheorem{proposition}[theorem]{Proposition}

\newtheoremstyle{boldremark}
  {3pt}              
  {3pt}              
  {\normalfont}      
  {}                 
  {\bfseries}        
  {.}                
  { }                
  {}                 
\theoremstyle{boldremark}
\newtheorem{remark}{Remark}

\newtheorem{definition}{Definition}

\newcommand{\argmin}[1]{\underset{#1}
{\operatorname{arg}\!\operatorname{min}}\;}

\newcommand{\E}{\mathbb{E}}

\newcommand{\R}{\mathbb{R}}

\renewcommand{\P}{\mathbb{P}}

\newcommand{\diag}{\text{diag}}
\newcommand{\Cov}{\text{Cov}}
\newcommand{\op}{\mathrm{op}}
\newcommand{\Var}{\text{Var}}

\title{Convex Clustering of Interacting Diffusions: Non-Asymptotic Recovery Guarantees}
\author{Elise Bayraktar \thanks{LPSM, Sorbonne Université, 4 place Jussieu. 75005 Paris, France}
\and Francesco Iafrate  \thanks{Department of Mathematics, University of Hamburg, Bundesstr. 55, 20146 Hamburg, Germany}
\and Francisco Pina \thanks{Department of Mathematics, University of Luxembourg, Maison du Nombre, 6 Avenue de la Fonte, 4364 Esch-sur-Alzette, Luxembourg} 
}

\begin{document}

\date{\today}
\maketitle

\begin{abstract}
Clustering is a central problem in unsupervised learning, and convex clustering has become one of its most prominent approaches. While recovery guarantees are well established for independent observations, much less is known for data exhibiting dependence both over time and across agents. We study this problem for systems of linearly interacting diffusions observed along a single trajectory, where agents belonging to the same group share the same interaction profile.
We formulate latent group recovery as a convex clustering problem by introducing a weighted group fused Lasso penalty on the rows of the drift matrix. We establish non-asymptotic guarantees for exact partition recovery and derive sufficient observation-horizon conditions in fixed and high-dimensional regimes. Building on the recovered partition, we construct a post-clustering estimator of the class-level interaction matrix and establish a non-asymptotic bound for its estimation error. We further establish the agglomerative property of the regularization path and study data-driven tuning parameter selection. Finally, numerical experiments illustrate our theoretical findings.
\noindent

\vspace{.5cm}
\noindent
 \textit{Keywords: unsupervised learning, convex clustering, group fused lasso, adaptive penalties, non-stationary processes, stochastic differential equations, high-dimensional statistics.}  \\ 


\end{abstract}

\tableofcontents

\maketitle

\section{Introduction}

Clustering is a fundamental problem in unsupervised learning, aiming to uncover groups of observations with similar characteristics without prior knowledge of their memberships. Among the many approaches developed to address this problem, convex clustering has emerged as a particularly promising methodology, attracting increasing attention in the machine learning literature. Its main appeal lies in a different way of approaching group discovery: rather than assigning observations to a pre-specified number of clusters, it formulates clustering as a convex optimization problem in which pairwise fusion penalties determine which observations are grouped together. This allows both the number of clusters and their memberships to be inferred directly from the data. 

The growing interest in convex clustering has led to research along several complementary directions. These include the development of efficient optimization algorithms \cite{chi2015splitting}, the study of statistical properties such as prediction error bounds \cite{tan2015statistical}, and the establishment of exact cluster recovery guarantees, which identify conditions under which the estimated partition coincides with the true one \cite{panahi2017clustering,sun2021convex}. Further work has investigated the geometric principles underlying exact recovery, particularly the balance between within-group dispersion and between-group separation; see also the recent review \cite{chi2026and}. Other contributions have explored the hierarchical structure of fusion paths and their connections with classical clustering procedures \cite{chiquet2017fast}.

However, most of this literature concerns static data, where the observations to be clustered are directly available as vectors. A more challenging setting arises when data evolve over time and exhibit temporal dependence and dependence across components. In this case, data usually take the form of trajectories, and the underlying group structure may not be directly visible from their values, but rather encoded in their dynamical behaviour and dependence patterns. This setting raises a fundamental question: \textit{ how can convex clustering be extended to identify latent group structures from time-dependent and correlated data?}

Stochastic differential equations (SDEs) provide a natural framework for modelling such phenomena, describing the time evolution of stochastic processes through deterministic interactions and random fluctuations. They arise in a broad range of applications, including biology \cite{allen2014derivation,braumann2019introduction}, physics and chemistry \cite{gardiner2004handbook}, and economics and finance \cite{braumann2019introduction,vasicek1977equilibrium}. Of particular interest in this work are systems of interacting diffusions, where the dynamics of each component also depend on the state of the others. In these systems, the interaction mechanisms governing the dependence between components can exhibit an underlying group structure, which motivates the problem of identifying groups according to how they interact.

Linear stochastic dynamics provide a natural approximation of interacting systems in physics and chemistry. Near a stable equilibrium, linearization of the deterministic dynamics, together with random fluctuations, leads to an Ornstein--Uhlenbeck (OU) process see, for instance, \cite{ElfEhrenberg2003,Lemons2002,VanKampen2007}.  Motivated by this approximation, we consider a \(d\)-dimensional system of interacting individuals governed by
\[
dX_t=-A^0X_t\,dt+dW_t,\qquad X_0=0,
\]
where \(W\) is a standard \(d\)-dimensional Brownian motion and \(A^0\in\mathbb R^{d\times d}\) is an unknown interaction matrix encoding the dynamics of the system.
We assume that the population is divided into an unknown number \(K\) of classes, according to how individuals interact with one another. These interactions are described by a latent \(K\times K\) matrix \(\Theta\), whose entries encode the interaction coefficients between classes. In this way, individuals in the same class share the same interaction coefficients with all classes, although their observed trajectories may differ substantially due to the independent Brownian fluctuations. The precise mathematical formulation of this structure is given in Section~\ref{sec:model}.

Recovering this latent partition raises several statistical challenges. The observations exhibit dependence both over time and across individuals, while group memberships are not directly observable from the trajectories and must be inferred from the underlying interaction structure. Moreover, the dynamics are non-ergodic, so standard long-time averaging arguments are not directly available. These difficulties are further compounded in high-dimensional settings, where the interaction matrix contains \(d^2\) entries but is governed by a much smaller number of unknown class-level coefficients.

The problem of clustering diffusion processes has been approached from different perspectives. Distance-based methods group individual trajectories according to the similarity of their estimated Markov operators \cite{de2010clustering}, while model-based approaches consider mixtures of independent diffusion processes, with heterogeneity arising from random effects in the drift or from different diffusion coefficients \cite{delattre2016mixtures,kusano2026model}. Other works study the supervised classification of diffusion paths \cite{denis2020consistent,denis2024nonparametric} or of interacting particle systems based on the trajectory of a single particle \cite{denis2026who}. Closer to our setting, \cite{lang2026multitype} considers heterogeneous interacting particle systems, recovering latent interaction types from multiple independent realizations through a combination of matrix sensing and \(K\)-means.

Our problem is complementary to these contributions. We aim to recover the partition of the individuals in an interacting system, based on their complete interaction profiles, from a single  observed realization. Exploiting the fact that individuals belonging to the same group share identical rows in the interaction matrix, we  propose a penalised maximum likelihood estimator of the form
\[
\widehat A
=
\operatorname*{argmin}_{A\in\mathbb R^{d\times d}}
\left\{
\mathcal L_T(A)
+\frac{\gamma_T}{2}\|A\|_F^2
+\lambda_T\sum_{1\leq i<j\leq d}
\|A_{i\cdot}-A_{j\cdot}\|_{T,\gamma}
\right\},
\]
where \(\mathcal L_T\) is the negative log-likelihood associated with the observed trajectory, and the remaining terms define a regularization penalty combining quadratic regularization with adaptive pairwise fusion. The latter encourages the rows of the estimated interaction matrix to coincide, inducing the underlying partition. The number of groups is then determined by the number of distinct rows of \(\widehat A\), without requiring it to be specified in advance. The precise construction of the estimator and its regularization terms is presented in Section~\ref{sec:model}.

On the other hand, our work also contributes to the literature on high-dimensional drift estimation for stochastic differential equations. The estimation of drift matrices in high-dimensional diffusion models has received considerable attention, particularly through regularized methods exploiting sparsity. This includes Ornstein--Uhlenbeck processes \cite{gaiffas2019sparse,ciolek2020dantzig,dexheimer2024lasso}, more general diffusion models \cite{suzuki2020penalized,trottner2023concentration,ciolek2025lasso,amorino2025sampling,degregorio2025adaptive,marushkevych2026consistent}, interaction network estimation \cite{iafrate2024ergodic,iafrate2026network}, and sparse recovery from repeated independent trajectories \cite{nakakita2025sparse,bayraktar2026sparse}. More recently, low-rank regularization has also been considered for drift estimation through weighted nuclear norm penalization \cite{WNEN2026}.

In our setting, the central challenge is to recover the unknown low-rank structure of the drift matrix from a high-dimensional system. Although the matrix contains \(d^2\) entries, it has rank at most \(K\) and is determined by only \(K^2\) distinct interaction coefficients once the partition is known. Unlike sparsity-based approaches, this structure allows all pairwise interactions to be non-zero, but the groups inducing it must themselves be recovered. We address this through pairwise fusion of the rows of the drift matrix, followed by a post-clustering maximum likelihood estimator of the reduced interaction matrix. This provides a complementary approach to high-dimensional drift estimation, in which the low-rank structure is not simply imposed, but recovered from the data. From this estimation perspective, the structural recovery is achieved through a pairwise fusion penalty, which can be viewed as an adaptive group version of the graph fused Lasso \cite{tibshirani2005sparsity,tibshirani2011solution}. Related group-fusion penalties have been used for structural break detection and coefficient clustering \cite{ma2023group,tang2016fused}. Since individuals have no natural ordering or prior grouping, we consider the complete graph and penalize differences between all pairs of rows of the drift matrix. The main contributions of our work are:

\textit{Non-asymptotic guarantees for exact recovery.} We establish non-asymptotic guarantees for recovering the true partition from a single observed trajectory. For any \(\delta\in(0,1)\), we derive explicit lower and upper bounds, \(\lambda_2\) and \(\lambda_1\), on the fusion parameter, and show that, under suitable conditions, 
\[
\mathbb P\bigl(\widehat{\mathcal C}=\mathcal C^0\bigr)
\geq 1-\delta,
\qquad \forall\,\lambda_T\in(\lambda_2,\lambda_1).
\]
The lower bound ensures fusion within groups, while the upper bound prevents distinct groups from merging and is governed by the minimum separation \(\Delta_{\min}\) between their interaction profiles. Thus, both the number of groups and their memberships are recovered exactly, up to relabelling. In fixed dimension, this further yields consistency as \(T\to\infty\) for suitable choices of the regularization parameters. A key technical challenge is the non-ergodicity of the process when \(K<d\), which we handle through an orthogonal decomposition into a \(K\)-dimensional Ornstein--Uhlenbeck process and \(d-K\) independent Brownian motions.

\textit{High-dimensional setting.} We also study the regime in which the dimension \(d\) grows with the observation horizon \(T\). For fixed \(K\), balanced group sizes and a fixed interaction matrix \(\Theta\), we show that, under suitable regularity conditions, exact recovery holds with probability tending to one provided that
\[
\frac{T}{d\log d}\longrightarrow\infty.
\]
We also consider mean-field scaling and unbalanced group sizes, characterizing how the required observation horizon depends on the interaction strength and the configuration of the latent groups.

\textit{Post-clustering estimation.} Once the partition has been recovered, we estimate the latent interaction matrix \(\Theta\) by maximum likelihood. On the event of exact recovery, this estimator coincides with the oracle estimator that assumes the true partition is known. We establish joint guarantees for partition recovery and estimation of \(\Theta\), showing that, at any fixed confidence level, the estimation error is of order \(T^{-1/2}\) in fixed dimension and \(1/(d\sqrt{T})\) under mean-field scaling with balanced groups and fixed \(K\).

\textit{Agglomerative property and tuning parameter selection}. We establish that the estimated partitions are nested along the regularization path: for fixed \(\gamma_T>0\), fused individuals remain in the same group as \(\lambda_T\) increases. We also propose a BIC-type criterion for selecting the partition and establish its asymptotic guarantees. The finite-sample performance of the methodology is assessed through simulations.

The remainder of the paper is organized as follows. Section~\ref{sec:model} introduces the stochastic model, the underlying clustering structure and the proposed estimation procedure, including the post-clustering estimator of the interaction matrix. Section~\ref{sec:main-results} presents our main theoretical results, covering exact cluster recovery, the fixed-dimensional and high-dimensional regimes, and estimation of the interaction matrix. Section~\ref{sec:practical} establishes the agglomerative property of the regularization path and introduces a BIC-type criterion for data-driven tuning parameter selection. Section~\ref{sec:numerical} assesses the finite-sample performance of the proposed methodology through numerical experiments, considering both balanced and high-dimensional settings. Finally, Section~\ref{sec:proofs} contains the proofs of the main results, while Appendix~\ref{app:ou-balanced} provides additional numerical results.

\paragraph{Notation.}

All random variables and stochastic processes are defined on a filtered probability space \((\Omega,\mathcal F,(\mathcal F_t)_{t\geq0},\mathbb P)\). For an event \(E\), we write \(E^c\) for its complement, and for a finite set \(C\), we write \(|C|\) for its cardinality.  For \(a,b\in\mathbb R\), we write \(a\wedge b:=\min\{a,b\}\) and \(a\vee b:=\max\{a,b\}\).

All vectors are understood as column vectors, and \(A^\top\) denotes the transpose of a vector or matrix \(A\). For \(x,y\in\mathbb R^m\), we write $\langle x,y\rangle:=x^\top y$ for the Euclidean scalar product and \(\|x\|_2\) for the Euclidean norm. We denote by $\mathbb S^{m-1}$ the unit sphere of \(\mathbb R^m\).

For a matrix \(A\in\mathbb R^{m\times n}\), we write \(A_{ij}\) for its \((i,j)\)-th entry, \(A_{i\cdot}\in\mathbb R^n\) for its \(i\)-th row, regarded as a column vector, and \(A_{\cdot j}\in\mathbb R^m\) for its \(j\)-th column. We denote by \(\operatorname{tr}(A)\) and \(\det(A)\) its trace and determinant, respectively, whenever \(A\) is square, and by \(\operatorname{rank}(A)\) its rank. The column space of \(A\) is denoted by \(\operatorname{Im}(A)\), and its orthogonal complement by \(\operatorname{Im}(A)^\perp\). The Frobenius and operator norms of \(A\) are defined as
\[
\|A\|_F:=\big(\operatorname{tr}(A^\top A)\big)^{1/2},
\qquad
\|A\|_{\mathrm{op}}
:=\sup_{u\in\mathbb S^{n-1}}\|Au\|_2.
\]
We denote by \(\sigma_{\min}(A)\) the smallest singular value of a square matrix \(A\). For a symmetric matrix \(A\), \(\tau_{\min}(A)\) and \(\tau_{\max}(A)\)  denote its smallest and largest eigenvalues, respectively. We write \(A\succeq0\) (respectively, \(A\succ0\)) when \(A\) is positive semidefinite (respectively, positive definite), and \(A\preceq B\) when \(B-A\succeq0\). For a positive semidefinite matrix \(A\), \(A^{1/2}\) denotes its unique positive semidefinite square root, and \(A^{-1/2}:=(A^{1/2})^{-1}\) whenever \(A\) is positive definite. We denote the \(m\times m\) identity matrix by \(I_m\), and write \(\operatorname{diag}(a_1,\ldots,a_m)\) for the diagonal matrix with diagonal entries \(a_1,\ldots,a_m\).

For a continuous local martingale \(M\), possibly vector-valued, \(\langle M\rangle_t\) denotes its matrix-valued quadratic variation process. We write \(G\sim\mathcal N(0,1)\) for a standard Gaussian random variable. For \(T>0\), we define
\[
\mathcal H_T:=L^2([0,T],dt/T),
\]
the space of square-integrable real-valued functions on \([0,T]\), equipped with the normalized inner product
\[
\langle f,g\rangle_{\mathcal H_T}
:=\frac1T\int_0^T f(t)g(t)\,dt,
\]
and the induced norm $\|f\|_{\mathcal H_T}:=\langle f,f\rangle_{\mathcal H_T}^{1/2}.$
For positive sequences \((a_T)\) and \((b_T)\), we write \(a_T=O(b_T)\) if \(a_T\leq Cb_T\) for a constant \(C>0\) independent of \(T\) and \(d\), for all sufficiently large \(T\). We write \(a_T\asymp b_T\) if \(a_T=O(b_T)\) and \(b_T=O(a_T)\), and \(a_T\ll b_T\), or equivalently \(b_T\gg a_T\), if \(a_T/b_T\to0\).

\section{Model and statistical framework}\label{sec:model}

We introduce the stochastic model and its underlying clustering
structure, before presenting our two-step procedure for cluster
recovery and estimation of the latent interaction matrix.

\subsection{Stochastic dynamics and clustering structure}
We consider a system of $d$ interacting agents whose states evolve continuously over time. We model their joint dynamics through a \(d\)-dimensional Ornstein--Uhlenbeck process
\begin{equation}\label{eq:system}
dX_t=-A^0X_t\,dt+dW_t,\qquad X_0=0,
\end{equation}
where \(X_t=(X_t^1,\ldots,X_t^d)^\top\in\mathbb R^d\) denotes the state of the agents at time $t$,
\(W_t\) is a \(d\)-dimensional standard Brownian motion, and
\(A^0\in\mathbb R^{d\times d}\) is the unknown drift interaction matrix.
We assume that the \(d\) agents can be grouped into a relatively
small number \(K\ll d\) of classes, which determine the interaction
structure of the system. 
Motivated by \cite[Definition 1]{tan2015statistical} we formalize this idea with the following definition.
\begin{definition}
    Two agents $i$ and $j$ of the system \eqref{eq:system}  belong to the same class if and only if the rows $A^0_{i \cdot}$ and $A^0_{j \cdot}$ 
    are identical. 
\end{definition}

\noindent
Hence, there exist vectors
\[
\alpha_1^0,\ldots,\alpha_K^0\in\mathbb R^d
\]
such that
\[
A^0_{i\cdot}=\alpha_k^0,\qquad i\in C_k.
\]
Agents belonging to the same class share
the same interaction pattern, and the interaction between two
agents depends only on the classes to which they belong. More precisely, we make the following assumption. 
\begin{assumption}\label{ass:clusters}
    There exist a latent interaction matrix
    \(\Theta\in\mathbb R^{K\times K}\) and a surjective map
    \(\pi:\{1,\ldots,d\}\to\{1,\ldots,K\}\), representing the
    unknown class assignment, such that the true interaction
    matrix \(A^0\) satisfies
    \[
    A^0_{ij}=\Theta_{\pi(i),\pi(j)},
    \qquad i,j=1,\ldots,d.
    \]
\end{assumption}
\noindent
Thus, although the system consists of \(d\) agents, its interaction
structure is governed by only \(K^2\) population-level coefficients. For each \(k\in\{1,\ldots,K\}\), let
\[
C_k:=\{i\in\{1,\ldots,d\}:\pi(i)=k\}
\]
denote the set of agents belonging to class \(k\), and let $n_k = |C_k|$
be its cardinality. Then
\[
\mathcal C^0=\{C_1,\ldots,C_K\}
\]
defines the true partition of \(\{1,\ldots,d\}\). Under Assumption \ref{ass:clusters}, the interaction profiles \(\alpha_k^0\) can be characterized  by
\[
\alpha_k^0
=
\big(\Theta_{k,\pi(1)},\ldots,
\Theta_{k,\pi(d)}\big)^\top.
\]
The surjectivity of the map $\pi$ guarantees that there are no empty classes. Throughout the paper, partitions are identified up to a permutation of the class labels.

The next assumption ensures that distinct classes have different interaction patterns and are separated by a positive distance.

\begin{assumption}\label{ass:minimum-separation}
The minimum separation between distinct clusters satisfies
\[
\Delta_{\min}:=\min_{1\leq k<\ell\leq K}\|\alpha_k^0-\alpha_\ell^0\|_2>0.
\]
\end{assumption}

\subsection{Weighted group fused Lasso estimator}
The main objective of this work is to perform unsupervised
classification of the \(d\) interacting agents. More precisely,
we aim to identify the latent class structure underlying the
observed system by assigning each agent to its corresponding
population, while simultaneously determining the unknown number
of classes \(K\).


To address this problem, we bring the convex clustering framework
into the setting of interacting diffusion systems. In particular,
we employ a weighted group fused Lasso penalty, which encourages
the rows of the drift matrix to coincide when the corresponding
agents share the same interaction profile. This allows us to
recover the latent class structure directly from the data, without
specifying the number of classes or their membership in advance. By Girsanov's theorem, 
the negative log-likelihood associated with continuous observation
over the interval \([0,T]\), up to an additive constant independent
of \(A\), is given by
\begin{equation}\label{likelihood}
\mathcal L_T(A)
=
\frac1T\int_0^T(AX_t)^\top dX_t
+\frac1{2T}\int_0^T\|AX_t\|_2^2\,dt.
\end{equation}
To construct the weighted group fused Lasso criterion, we
introduce the empirical covariance matrix of the process
\begin{equation}\label{Ct}
    C_T:=\frac1T\int_0^T X_tX_t^\top\,dt.
\end{equation}
and the regularized empirical covariance matrix
\[
C_T^\gamma:=C_T+\gamma_T I_d,
\qquad \gamma_T>0,
\]
which is positive definite.
We then define the estimator
\begin{equation}\label{eq:estimator}
    \widehat A\in
\operatorname*{argmin}_{A\in\mathbb R^{d\times d}}Q_T(A),
\end{equation}
where
\begin{equation}\label{eq:loss}
    Q_T(A)
=
\mathcal L_T(A)
+\lambda_T\sum_{i<j}
\left\|(C_T^\gamma)^{1/2}(A_{i\cdot}-A_{j\cdot})\right\|_2
+\frac{\gamma_T}{2}\|A\|_F^2,
\end{equation}
with \(\lambda_T,\gamma_T>0\) denoting the regularization
parameters. 
The criterion $Q_T$ has three components. The first is the negative log-likelihood, which is quadratic in $A$. The second component is the fusion penalty, which is expressed in the same geometry, that is
\[
(A_{i\cdot}-A_{j\cdot})^\top C_T^\gamma\,(A_{i\cdot}-A_{j\cdot})=\frac1T\int_0^T\big(A_{i\cdot}^\top X_t-A_{j\cdot}^\top X_t\big)^2\,dt + \gamma_T\|A_{i\cdot}-A_{j\cdot}\|_2^2 , 
\]
meaning that two agents are compared through the difference between their drifts along the trajectory, up to a Euclidean correction. 
The third component is the $\ell_2$ penalty, where, in analogy with Elastic Net, the ridge stabilises the estimator when the regressors (here, the components of the trajectory itself) are strongly dependent \cite{zou2005regularization}; see \cite{degregorio2025adaptive} for diffusion processes. In fact, over a finite horizon the empirical covariance matrix $C_T$ may be poorly conditioned. The ridge term makes $Q_T$ strictly convex whatever the sample, so that $\widehat A$ is always unique. 
Moreover, in Section~\ref{sec:agglomerative}, we show that \eqref{eq:loss} is equivalent to a quadratic convex clustering problem with uniform weights for the ridge estimator, up to a change of coordinates.


\subsection{Post-clustering estimation of the latent interaction matrix}
\label{sec:post-clustering}
The weighted group fused Lasso estimator allows us to recover the partition induced by the interaction profiles of \(A^0\). This reveals which individuals share the same interaction pattern, but a fuller understanding of the system also requires characterizing how the resulting groups interact with one another. These interactions are encoded in the latent matrix \(\Theta\), which provides a class-level description of the system. We therefore consider the estimation of \(\Theta\) as a second inferential task, building on the partition recovered in the first step.

To describe this estimation problem, we first consider the representation induced by the true partition. Let \(Z\in\mathbb R^{d\times K}\) be the membership matrix, with \(Z_{ik}=\mathbf 1_{\{i\in C_k\}}\), and set \(N=\operatorname{diag}(n_1,\ldots,n_K)\). Since \(Z^\top Z=N\), the matrix \(H:=ZN^{-1/2}\) has orthonormal columns. We can therefore write
\begin{equation}\label{eq:reduced-drift}
A^0=Z\Theta Z^\top=HBH^\top,\qquad B:=N^{1/2}\Theta N^{1/2}.
\end{equation}
The matrix \(B\in\mathbb R^{K\times K}\) combines the class-level interaction coefficients with the corresponding cluster sizes and describes the drift of the dynamics projected onto the subspace spanned by the columns of \(H\). Throughout, we refer to \(B\) as the reduced drift matrix and impose the following stability condition on it.
\begin{assumption}\label{assump:B}
    There exist constants $M\geq 1$, $\mu>0$ and $L>0$, possibly depending on \(d\), \(K\) and the cluster sizes, such that $\forall t\geq 0,$
\begin{equation}
    \|e^{-Bt}\|_{\op}\leq Me^{-\mu t} \hspace{0.4cm}\text{and}\hspace{0.4cm} \|B\|_{\op}\leq L. 
\end{equation}

\end{assumption}

\begin{remark}
Assumption~\ref{assump:B} requires all eigenvalues of $B$ to have positive
real part. Since $B=N^{1/2}\Theta N^{1/2}$, stability is a joint property
of the interaction matrix $\Theta$ and the cluster sizes, and no symmetry,
sign or stability condition is imposed on the latent matrix $\Theta$ alone. This allows for
a very general class of interaction mechanisms between and within groups.
\end{remark}
\noindent
Let $U_t:=H^\top X_t$. Projecting the dynamics of $X_t$ onto the columns of $H$ gives
\begin{equation}\label{eq:reduced-ou}
dU_t=-BU_t\,dt+dW_t^{(1)},\qquad W_t^{(1)}:=H^\top W_t,
\end{equation}
where $W^{(1)}$ is a standard $K$-dimensional Brownian motion since $H^\top H=I_K$.
Thus, once the true partition is known, the estimation of $\Theta$ reduces to the estimation of the drift matrix $B$ of a $K$-dimensional Ornstein--Uhlenbeck process.

Let $\widehat{\mathcal C}=\{\widehat C_1,\ldots,\widehat C_{\widehat K}\}$ denote the estimated partition, so that two agents $i$ and $j$ belong to the same estimated cluster if and only if $\widehat A_{i\cdot}=\widehat A_{j\cdot}$, and let $\widehat n_k:=|\widehat C_k|$. We define the corresponding membership matrix $\widehat Z\in\mathbb R^{d\times\widehat K}$ and the diagonal matrix of cluster sizes $\widehat N=\diag(\widehat n_1,\ldots,\widehat n_{\widehat K})$. Set
\[
\widehat H:=\widehat Z\widehat N^{-1/2},\qquad \widehat U_t:=\widehat H^\top X_t.
\]
On the event $\{\widehat{\mathcal C}=\mathcal C^0\}$, up to a permutation of the cluster labels, we have $\widehat K=K$, $\widehat H=H$ and $\widehat N=N$. Then $\widehat U_t=U_t$, and the estimation of $B$ is that of the drift matrix of a $K$-dimensional Ornstein--Uhlenbeck process. This motivates the following post-clustering estimator, based on the maximum likelihood estimator
\begin{equation}\label{eq:post-B}
\widehat B^{\mathrm{post}}:=- \widehat H^\top\left(\int_0^T  d X_t\,X_t^\top  \right)\widehat H \left(\int_0^T\widehat U_t\widehat U_t^\top\,dt\right)^{-1}.
\end{equation}
The corresponding estimator of the latent interaction matrix is
\begin{equation}\label{eq:post-theta}   \widehat\Theta^{\mathrm{post}}:=\widehat N^{-1/2}\widehat B^{\mathrm{post}}\widehat N^{-1/2}. 
\end{equation}

\section{Main result }\label{sec:main-results}

In this section, we establish the theoretical properties of the proposed estimators. We first derive an oracle result for exact cluster recovery and establish non-asymptotic guarantees that quantify the conditions under which the true partition can be recovered with high probability. We then investigate the implications of these guarantees in fixed-dimensional and high-dimensional regimes, characterizing how the observation horizon required for exact recovery scales with other parameters of the model. Finally, we establish guarantees for the post-clustering estimation of the latent interaction matrix, showing that, upon exact cluster recovery, the resulting estimator coincides with the oracle estimator based on the true partition.

\subsection{Exact cluster recovery}

Cluster recovery is affected by stochastic fluctuations at two
levels: one associated with individual interaction profiles and
the other with cluster representatives.
For each component \(i\in\{1,\ldots,d\}\), we define the martingale term
\begin{equation}\label{martingaleTerm}
    \xi_{T,i}:=\frac1T\int_0^T X_t\,dW_t^i.
\end{equation}
For each cluster \(C_k\),
we further define the cluster-averaged noise term
\begin{equation}\label{clusterMartingaleTerm}
    \overline \xi_{T,k}:=\frac1{n_k}\sum_{i\in C_k}\xi_{T,i}.
\end{equation}
The following theorem establishes exact cluster recovery on
the intersection of the following three \emph{oracle events}:
\begin{align}
\mathcal B_1 &:= \left\{ \max_{1\leq k\leq K} \left[
\frac{\|(C_T^\gamma)^{-1/2}\overline\xi_{T,k}\|_2}{\sqrt{c_0}}
+ \frac{\gamma_T}{c_0}\|\alpha_k^0\|_2
+ \frac{\lambda_T(d-n_k)}{\sqrt{c_0}} \right]
< \frac{\Delta_{\min}}{2} \right\}, \label{event:B1}\\
\mathcal B_2 &:= \left\{ \max_{1\leq k\leq K}
\max_{\substack{i,j\in C_k\\ i\neq j}}
\frac{\|(C_T^\gamma)^{-1/2}(\xi_{T,i}-\xi_{T,j})\|_2}{n_k}
\leq \lambda_T \right\}, \label{event:B2}\\
\mathcal B_3 &:= \left\{ \tau_{\min}(C_T)\geq c_0 \right\}, \qquad c_0>0.
\label{event:B3}
\end{align}
The events $\mathcal B_1$ and $\mathcal B_2$ reflect the classical
distinction between within-cluster variability and between-cluster
separation in clustering problems. In our setting, however, these
quantities concern stochastic trajectories.

The event $\mathcal B_1$ controls the deviations of the estimated
cluster representatives from their true counterparts. These deviations
arise from the cluster-averaged noise $\overline\xi_{T,k}$ and from
the bias induced by the two regularization terms. Their magnitude
must remain sufficiently small relative to the minimum separation
$\Delta_{\min}$ to prevent distinct clusters from merging.

On the other hand, since agents belonging to the same cluster share
the same interaction profile, the differences
$\xi_{T,i}-\xi_{T,j}$ capture within-cluster stochastic fluctuations. The event $\mathcal B_2$
ensures that the penalty is sufficiently large to compensate for such fluctuations. This distinction between within-cluster
dispersion and between-cluster separation is analogous to that
underlying the recovery guarantees for classical convex
clustering~\cite{panahi2017clustering,sun2021convex}.

Finally, the event \(\mathcal B_3\) ensures that the smallest eigenvalue of the empirical covariance matrix is bounded away from zero, preventing \(C_T\) from becoming nearly singular, even though the drift matrix \(A^0\) is rank-deficient.

\begin{theorem}\label{theorem:OracleClusterConsistency} Under Assumption \ref{ass:minimum-separation}, let $\widehat A$ be the estimator defined in \eqref{eq:estimator}, and let $\widehat{\mathcal C}$ denote the row partition induced by $\widehat A$. Then, on the event $\mathcal{B}_1\cap \mathcal{B}_2\cap \mathcal{B}_3$, the proposed estimator achieves exact recovery of the true clustering, that is,
\begin{equation}
    \widehat{\mathcal C}=\mathcal C^0.
\end{equation}
\end{theorem}
\noindent
The proof of Theorem \ref{theorem:OracleClusterConsistency} can be consulted in Section \ref{proof:OracleClusterCOnsistency}.\\

To establish a non-asymptotic guarantee for exact cluster recovery, we take $c_0=1/(4L)$ and introduce the following quantities
\[
A_{\max}:=\max_{1\leq k\leq K}\|\alpha_k^0\|_2,\qquad n_{\min}:=\min_{1\leq k\leq K}n_k,\qquad m:=\max\{K,d-K\}.
\]
For $\gamma_T>0$, we define
\begin{equation}
\Psi_T(\gamma_T)
:=\left[
\log\left(1+\frac{c_KM^2}{2\mu\gamma_T}\right) + \log\left(1+\frac{T}{2\gamma_T}\right)
\right].
\end{equation} 
where $c_K:=(\E|G|^K)^{2/K}$ with $G\sim\mathcal N(0,1)$.
For $\delta\in(0,1)$, let
\begin{align}
    \lambda_1 &:= \frac{\Delta_{\min}}{12 \sqrt{L}(d - n_{\min})},\\
    \lambda_2 &:= \sqrt{\frac{8m}{Tn_{\min}^2}\Bigl[\log\left(\frac{3d(d-1)}{2\delta}\right) + \Psi_T(\gamma_T)\Bigr]}
\end{align}
Finally, define
\begin{equation}
\rho_T:=\frac{\lambda_2}{\lambda_1}=
\sqrt{
\frac{1152 L m(d-n_{\min})^2}
{Tn_{\min}^2 \Delta_{\min}^2}
\left[
\Psi_T(\gamma_T)
+
\log\left(\frac{3d(d-1)}{2\delta}\right)
\right]
}.
\end{equation}

\begin{theorem}\label{theorem:NonasymptoticGuarantees}
Suppose that Assumptions~\ref{ass:clusters}, \ref{ass:minimum-separation} and~\ref{assump:B} hold. Let $d\geq 3$, $2\leq K < d$ and $\delta\in(0,1)$. There exists a universal constant $C>0$ such that, if
\begin{equation}\label{eq:TimeRequirement}
T\geq C\max\left\{\frac{M^4L^2}{\mu^3}\left(K+\log\frac{15}{\delta}\right),\frac{M^2L}{\mu^2}\left(d+\log\frac{15}{\delta}\right)\right\},
\end{equation}
\begin{equation}\label{eq:ConditionGamma_T}
      0<\gamma_T<\frac{\Delta_{\min}}{24 L A_{\max}}.
\end{equation}
and
\begin{equation}\label{eq:ConditionRho_T}
    \rho_T < 1,
\end{equation}
Then the interval  $(\lambda_2, \lambda_1)$ is non-empty and for any  $\lambda_T \in (\lambda_2, \lambda_1)$ we have that 
\begin{equation}
    \P(\widehat{\mathcal{C}} = \mathcal{C}^0) \geq 1 - \delta.
\end{equation}
\end{theorem}
\begin{proof}
    By Theorem \ref{theorem:OracleClusterConsistency}, exact recovery holds on $\mathcal{B}_1 \cap \mathcal{B}_2 \cap \mathcal{B}_3.$ Therefore, by union bound, 
\begin{equation}
        \P(\widehat{\mathcal{C}} = \mathcal{C}^0) \geq 1 - \sum_{i=1}^3 \P(\mathcal{B}_i^c).
\end{equation}
We control the three complementary probabilities separately.
First, since \eqref{eq:ConditionGamma_T}, \eqref{eq:ConditionRho_T} and $\lambda_T<\lambda_1$ hold, applying Proposition \ref{Prop:control-B1} with $\delta_1 = \delta/3$ provides that  $\P(\mathcal{B}_1^c)\leq  \delta/3.$
Similarly, since $\lambda_T > \lambda_2$, applying Proposition \ref{prop:control-B2} with $\delta_2 = \delta/3$ ensures that $\P(\mathcal{B}_2^c)\leq  \delta/3.$ 
Finally, since \eqref{eq:TimeRequirement} holds,  Proposition \ref{prop:control-B3} with confidence parameter \(\delta_3 = \delta/3\) provides that $\mathbb \P(\mathcal{B}_3^c)\leq  \delta/3.$
Combining the three bounds, proves the result.
\end{proof}

\begin{remark}
Theorem 3.2 provides a non-asymptotic guarantee for exact cluster recovery. A key requirement for this result is what we call the {compatibility condition} \(\rho_T<1\), which ensures that the two constraints on the regularization parameter can be simultaneously satisfied. Equivalently, the compatibility condition can be expressed as 
\[
\Delta_{\min}>\frac{d-n_{\min}}{n_{\min}}\sqrt{\frac{1152Lm}{T}\left[\Psi_T(\gamma_T)+\log\left(\frac{3d(d-1)}{2\delta}\right)\right]}.
\]
This formulation makes explicit how the minimum separation required for exact cluster recovery depends on the observation time, the number of agents, and the balance of the classes providing  a theoretical characterization of the parameter regimes in which exact recovery can be established with high probability.
\end{remark}

\subsection{Discussion and asymptotic regimes}
\label{sec:discussion}

We now investigate the asymptotic implications of Theorem~\ref{theorem:NonasymptoticGuarantees}, deriving sufficient conditions for exact cluster recovery under different asymptotic regimes. We first consider the classical large-\(T\) setting, with the dimension and the model parameters held fixed. We then turn to high-dimensional regimes, where the dimension and other quantities governing the model may also vary with the observation horizon. Our purpose is to highlight the interplay between the observation horizon, the dimension, the interaction strength and the relative sizes of the clusters. 

\subsubsection{Classical scenario: Fixed-dimensional regime.}

We first consider the case where the dimension $d$, the partition
$\mathcal C^0$ and the latent interaction matrix $\Theta$ are fixed,
while the observation horizon $T$ tends to infinity.
Cluster consistency then follows from
Theorem~\ref{theorem:NonasymptoticGuarantees} for a simple
choice of the regularization parameters.

\begin{corollary}\label{cor:fixed-dimension}
Suppose that Assumptions \ref{ass:clusters},~\ref{ass:minimum-separation}
and~\ref{assump:B} hold. For some $s\in(0,1/2)$, let
\[
    \gamma_T=T^{-1},\qquad \lambda_T=T^{-s}.
\]
Then, the weighted group fused Lasso estimator is cluster consistent,
that is,
\[
    \P(\widehat{\mathcal C}=\mathcal C^0)
    \longrightarrow 1
    \qquad\text{as } T\to\infty.
\]
\end{corollary}

\begin{proof}
Let $\delta_T=T^{-r}$ for some $r>0$.
Conditions~\eqref{eq:ConditionGamma_T}
and~\eqref{eq:TimeRequirement} hold for all sufficiently large $T$.
Moreover, since $\Psi_T(T^{-1})=O(\log T)$, we have
\[
    \lambda_2=O\left(\sqrt{\frac{\log T}{T}}\right),
\]
while $\lambda_1$ is a positive constant.
Hence, for any $s\in(0,1/2)$, the choice $\lambda_T=T^{-s}$
belongs to the admissible interval $(\lambda_2,\lambda_1)$
for all sufficiently large $T$.
Applying Theorem~\ref{theorem:NonasymptoticGuarantees}
concludes the proof.
\end{proof}

\subsubsection{High-dimensional regimes.}
We now consider three high-dimensional regimes in which the dimension \(d\) grows with the observation horizon \(T\). In this setting, the quantities entering Assumptions \ref{ass:clusters},  and \ref{assump:B}, as well as the minimum separation \(\Delta_{\min}\), may vary with \(d\). We examine their asymptotic behaviour in each regime and use Theorem \ref{theorem:NonasymptoticGuarantees} to derive sufficient observation horizons for exact cluster recovery. Throughout, we keep the number of classes \(K\) fixed and consider a sequence of latent interaction matrices \(\Theta_d\), built from a fixed reference matrix \(\Theta_0\in\mathbb R^{K\times K}\), assumed symmetric positive definite. 

\paragraph{Balanced and unbalanced clusters.}
We first consider fixed interaction coefficients, \(\Theta_d=\Theta_0\), and examine two different class-size configurations. In the balanced setting, all classes grow proportionally with the population size $n_k\asymp d, k=1,\ldots,K.$
For  the unbalanced setting, for some \(\beta\in(0,1)\), we assume
\[
n_1\asymp d^\beta,\qquad
n_k\asymp d,\quad k=2,\ldots,K,
\]
where the parameter \(\beta\) controls the size of the smallest class, with values closer to one corresponding to more balanced configurations.

To understand how these configurations affect cluster recovery, for any two distinct classes \(C_k\) and \(C_\ell\), we have that 
\begin{equation}\label{eq:cluster-separation-scaling}
\|\alpha_k^0-\alpha_\ell^0\|_2^2
=
\sum_{j=1}^K n_j
\big((\Theta_d)_{kj}-(\Theta_d)_{\ell j}\big)^2.
\end{equation}
In the balanced setting, the rows of \(\Theta_0\) are pairwise distinct and all class sizes are of order \(d\), so that
$\Delta_{\min}\asymp\sqrt d.$

Since the minimum separation \(\Delta_{\min}\) plays a key role in the compatibility condition, we examine how it scales with the dimension \(d\) in these different regimes.
In the unbalanced setting, the separation between classes depends on how their interaction profiles differ. Two situations may arise. If every pair of classes differs in its interactions with at least one of the larger classes, then form \eqref{eq:cluster-separation-scaling}, we observe that these differences are repeated across \(O(d)\) agents, yielding \(\Delta_{\min}\asymp\sqrt d\), as in the balanced setting. Otherwise, there exists a pair of classes whose interactions with all larger classes coincide. Since \(\Theta_0\) is positive definite, their interaction with the smallest class must differ, and their separation is therefore determined by its size, yielding \(\Delta_{\min}\asymp d^{\beta/2}\).

As we show next, these two situations lead to different sufficient observation horizons.
\begin{corollary}\label{cor:high-dimension}
Let $d\to\infty$ and set $c_0=1/(4L)$. Choose
\[
    \gamma_T=T^{-1},\qquad
    \lambda_T=\sqrt{\lambda_1\lambda_2},
\]
where $\lambda_1$ and $\lambda_2$ are defined as in
Theorem~\ref{theorem:NonasymptoticGuarantees}, with
$\delta=d^{-r}$ for some $r>0$.
Then the weighted group fused Lasso estimator is cluster
consistent, that is,
\[
    \P(\widehat{\mathcal C}=\mathcal C^0)
    \longrightarrow 1,
\]
under any of the following regimes.

\begin{enumerate}
    \item[(i)] \textit{Balanced clusters and fixed interactions.}
    Suppose that
    \[
        n_k\asymp d,\quad k=1,\ldots,K,\qquad
        \Theta_d=\Theta_0.
    \]
    Then it suffices that
    \[
        T\gg d\log d.
    \]


    \item[(ii)] \textit{Unbalanced clusters and fixed interactions.}
    Suppose that, for some $\beta\in(0,1)$,
    \[
        n_1\asymp d^\beta,\qquad
        n_k\asymp d,\quad k=2,\ldots,K,\qquad
        \Theta_d=\Theta_0.
    \]
    If the rows of $\Theta_0$ remain pairwise distinct
    after removing its first column, it suffices that
    \[
        T\gg d^{3-2\beta}\log d.
    \]
    Otherwise, it suffices that
    \[
        T\gg d^{4-3\beta}\log d.
    \]
\end{enumerate}
\end{corollary}
\noindent
The proof of Corollary~\ref{cor:high-dimension} is given
in Section~\ref{proof:high-dimension}.



\paragraph{Mean-field regime.}\label{sec:mean-field}

A natural regime in the study of large interacting systems arises when the strength of each pairwise interaction decreases inversely with the population size. This normalization prevents the cumulative interaction strength experienced by each particle from growing with the population size, and leads to the so-called mean-field regime. In our setting, this corresponds to taking
\[
\Theta_d=\frac{\Theta_0}{d},
\]
where \(\Theta_0\) is fixed.
The mean-field structure becomes apparent by considering the empirical distribution of each class,
\[
\mu_t^{\ell,d}
:=
\frac{1}{n_\ell}\sum_{j\in C_\ell}\delta_{X_t^j},
\qquad \ell=1,\ldots,K.
\]
Indeed, for an agent \(i\in C_k\), the dynamics in \eqref{eq:system} can be rewritten as
\[
dX_t^i
=
-\sum_{\ell=1}^K
\frac{n_\ell}{d}(\Theta_0)_{k\ell}
\int_{\mathbb R}x\,\mu_t^{\ell,d}(dx)\,dt
+dW_t^i.
\]
When the class proportions converge, this yields a multi-population mean-field system whose limiting dynamics are described by a coupled system of McKean--Vlasov equations.

Statistical inference for interacting particle systems has attracted growing interest in recent years (see, e.g., \cite{amorino2025polynomial,AmorinoEtAl2023,PavliotisZanoni2024}), with recent works focusing in particular on heterogeneous and multi-species systems \cite{lang2026multitype,NashEtAl2026}.  Our setting addresses a complementary question that remains relatively unexplored: how can latent particle classes be recovered from their shared interaction profiles when the entire population is observed through a single realization of the system?

However, when focusing on clustering by interaction patterns, the mean-field normalization comes at a cost. While the aggregate interaction strength remains controlled, the differences between the interaction profiles of distinct classes become progressively smaller as the population grows. In particular, from \eqref{eq:cluster-separation-scaling}, we have that
\[
\Delta_{\min}\asymp d^{-1/2}, 
\]
which makes the latent classes progressively harder to distinguish in contrast to the previous scenarios where $\Delta_{\min}\asymp\sqrt d$. Nevertheless, exact recovery remains possible, provided that the system is observed over a sufficiently long time horizon, as established by the following result.

\begin{corollary}\label{cor:mean-field}
Suppose that \(K\geq2\) and \(\Theta_0\) is fixed, 
and  as \(d\to\infty\),
\[
n_k\asymp d,\quad k=1,\ldots,K,
\qquad
\Theta_d=\frac{\Theta_0}{d}.
\]
Under the same choice of regularization parameters as in
Corollary~\ref{cor:high-dimension}, the weighted group fused Lasso estimator is cluster consistent, that is,
\[
\mathbb P(\widehat{\mathcal C}=\mathcal C^0)\longrightarrow1,
\]
provided that
\[
T\gg d^2\log d.
\]
\end{corollary}
\noindent
The proof is given jointly with that of Corollary~\ref{cor:high-dimension} in Section~\ref{proof:high-dimension}. 

\subsection{Estimation of the latent interaction matrix}
Having established sufficient conditions for exact cluster recovery, we now turn to the estimation of the latent interaction matrix \(\Theta\). We study the accuracy of the post-clustering estimator introduced in Section~\ref{sec:post-clustering}. Recall the definition of the post-clustering estimator of the interaction matrix \eqref{eq:post-theta}
\[\widehat\Theta^{\mathrm{post}}:=\widehat N^{-1/2}\widehat B^{\mathrm{post}}\widehat N^{-1/2}. 
\]
where
\[
\widehat B^{\mathrm{post}}:=- \widehat H^\top\left(\int_0^T  d X_t\,X_t^\top  \right)\widehat H \left(\int_0^T\widehat U_t\widehat U_t^\top\,dt\right)^{-1}.
\]
Next theorem establishes a non-asymptotic bound on the estimation error of $\widehat\Theta^{\mathrm{post}}$. The estimated clusters are relabeled to match the true clusters on the event of exact recovery.

\begin{theorem}\label{theo:estim_int_matrix}
Assume that the conditions of Theorem~\ref{theorem:NonasymptoticGuarantees} hold  for some $\delta\in(0,1)$. Then, for every $\eta\in(0,1-\delta)$, with probability at least $1-\delta-\eta$, we have simultaneously
\[
\widehat{\mathcal C}=\mathcal C^0
\]
and
\begin{equation}\label{eq:wieghtedFrobenius}
\left\|N^{1/2}(\widehat\Theta^{\mathrm{post}}-\Theta)N^{1/2}\right\|_F\leq\frac{4MLK}{\sqrt{2\mu\eta T}}.
\end{equation}
In particular,
\[
\|\widehat\Theta^{\mathrm{post}}-\Theta\|_F\leq\frac{4MLK}{n_{\min}\sqrt{2\mu\eta T}}.
\]
\end{theorem}
\noindent
Proof of Theorem \ref{theo:estim_int_matrix} can be consulted in Section \ref{proof:post-estimation}
\begin{remark}
For fixed $K$ and cluster sizes, the post-clustering estimator achieves the classical parametric rate $T^{-1/2}$ associated with drift estimation in Ornstein--Uhlenbeck processes. The dependence on $K$ reflects the dimension of the reduced system. Note that the weighted Frobenius in \eqref{eq:wieghtedFrobenius} can be written as
\[
\left\|N^{1/2}(\widehat\Theta^{\mathrm{post}}-\Theta)N^{1/2}\right\|_F^2=\sum_{k,\ell=1}^K n_kn_\ell\left(\widehat\Theta^{\mathrm{post}}_{k\ell}-\Theta_{k\ell}\right)^2.
\]
Each interaction coefficient $\Theta_{k\ell}$ appears $n_kn_\ell$ times in the original drift matrix $A^0$. The bound thus accounts for the multiplicity of each interaction coefficient in the full system. Finally, this results admit a natural interpretation in terms of the estimation error of the original drift matrix. Indeed, defining
\[
\widehat A^{\mathrm{post}}:=\widehat Z\widehat\Theta^{\mathrm{post}}\widehat Z^\top,
\]
we have, under the conditions of Theorem~\ref{theo:estim_int_matrix}, with probability at least $1-\delta-\eta$,
\[
\|\widehat A^{\mathrm{post}}-A^0\|_F\leq\frac{4MLK}{\sqrt{2\mu\eta T}}.
\]
\end{remark}

\section{Agglomerative property and tuning parameter selection}\label{sec:practical}

In this section, we address two practical aspects of the proposed 
estimator. First, we establish the agglomerative property of the 
sequence of partitions induced by the estimator along the 
regularization path. Second, we introduce a data-driven procedure 
for selecting the tuning parameter and investigate its consistency.

\subsection{Agglomerative property}\label{sec:agglomerative}
In convex clustering, increasing the fusion penalty leads to progressively coarser partitions, and the agglomerative property guarantees that previously fused individuals never separate, so that the resulting partitions form a nested hierarchy along the regularization path. This is a deterministic feature of the optimization problem, which is particularly useful for tuning parameter selection. We establish that this property also holds for our weighted group fused Lasso estimator by showing that, after a suitable change of coordinates, the penalized likelihood is equivalent to the standard convex clustering objective with uniform pairwise weights \cite{chiquet2017fast,jiang2020recovery}.

\begin{proposition}
\label{prop:agglomeration}
Fix $\gamma_T>0$ and denote by $\widehat A(\lambda_T)$
the weighted fused Lasso estimator associated with the regularization
parameter $\lambda_T$.
Then, for any $0\leq\lambda_T\leq\lambda_T'$,
\begin{equation}
    \widehat A_{i\cdot}(\lambda_T)
    =
    \widehat A_{j\cdot}(\lambda_T)
    \quad\Longrightarrow\quad
    \widehat A_{i\cdot}(\lambda_T')
    =
    \widehat A_{j\cdot}(\lambda_T').
\end{equation}
Consequently, the partitions induced by the estimator are nested
along the regularization path.
\end{proposition}
\noindent
The proof can be consulted in Section \ref{proof:agglomeration}. 

It is worth pointing out that the proof of the above result is based on the fact that \eqref{eq:estimator} can be equivalently formulated in quadratic form as 
\begin{equation}\label{eq:objective-quadratic}
    \min_{F\in\mathbb R^{d\times d}}
    \left\{
    \frac12\|F-\widehat A^{\mathrm{ridge}}
    (C_T^\gamma)^{1/2}\|_F^2
    +
    \lambda_T\sum_{i<j}
    \|F_{i\cdot}-F_{j\cdot}\|_2
    \right\}.
\end{equation}
where the ridge estimator is given by 
\[
    \widehat A^{\mathrm{ridge}}
    =
    -\left(\frac1T\int_0^T dX_t X_t^\top\right){(C_T^\gamma)}^{-1}
    \]
This formulation is also useful for an efficient computation of the solution. 

\subsection{Data-driven selection of the tuning parameter}\label{sec:ic}

Theorem~\ref{theorem:NonasymptoticGuarantees} guarantees exact recovery for every $\lambda_T$ in the interval $(\lambda_2,\lambda_1)$, whose endpoints depend on unknown quantities. In practice, the estimator is computed along a set of tuning parameters and one of the resulting partitions is selected by an information criterion evaluated at the post-clustering estimator. In this section we show that this procedure selects the true partition with high probability, asymptotically for large $T$. The result is the counterpart, in our setting, of \cite[Theorem 3.6]{haimerl2026latent}.

Fix $\gamma_T>0$ and let $\Lambda_T\subset[0,\infty)$ be a set of candidate tuning parameters. For $\lambda\in\Lambda_T$, let $\widehat{\mathcal C}_\lambda$ be the partition induced by the rows of $\widehat A_\lambda$, let $\widehat K_\lambda:=|\widehat{\mathcal C}_\lambda|$, and let $\widehat A^{\mathrm{post}}_\lambda$ be the post-clustering estimator of Section~\ref{sec:post-clustering} computed from $\widehat{\mathcal C}_\lambda$. Given a penalty level $\nu_T>0$, we select
\begin{equation}\label{eq:IC-def}
\widehat\lambda\in\operatorname*{argmin}_{\lambda\in\Lambda_T}\mathrm{IC}_T(\lambda),
\qquad
\mathrm{IC}_T(\lambda):=2\,\mathcal L_T\big(\widehat A^{\mathrm{post}}_\lambda\big)+\nu_T\,\widehat K_\lambda^2 ,
\end{equation}
where the penalty counts the $\widehat K_\lambda^2$ free coefficients of the refitted model. The usual BIC criterion corresponds to the choice $\nu_T=\log(T)/T$, while we denote with $\operatorname{BIC}^+$ the criterion corresponding to 
\[
\nu_T=\frac{\log(T)\log\log(T)}{T}.
\]
Following \cite{haimerl2026latent}, we split the candidates into correctly specified, under-fitted and over-fitted models,
\begin{align}
\Lambda_{0,T} &:= \{\lambda\in\Lambda_T:\widehat K_\lambda=K\},\\
\Lambda_{-,T} &:= \{\lambda\in\Lambda_T:\widehat K_\lambda<K\},\\
\Lambda_{+,T} &:= \{\lambda\in\Lambda_T:\widehat K_\lambda>K\}.
\end{align}
Let us introduce the event
\[
    \mathcal E_T:=
    \left\{
        \exists\,\lambda\in\Lambda_T:
        \widehat{\mathcal C}_\lambda=\mathcal C^0
    \right\},
\]
corresponding to the true partition appearing along the
regularization path.
Observe that, on $\mathcal E_T$, Proposition~\ref{prop:agglomeration}
implies that every candidate partition is either a refinement
or a coarsening of $\mathcal C^0$. In particular,
\[
    \lambda\in\Lambda_{0,T}
    \quad\Longleftrightarrow\quad
    \widehat{\mathcal C}_\lambda=\mathcal C^0.
\]
Consequently, all $\lambda\in\Lambda_{0,T}$ yield the same
post-clustering estimator and the same value of the
information criterion.

The following proposition establishes the consistency of
the information criterion conditional on the true partition
appearing along the regularization path.

\begin{proposition}
\label{prop:ic-consistency}
Suppose that Assumptions~\ref{ass:minimum-separation}
and~\ref{assump:B} hold, and that $d$, $\mathcal C^0$
and $\Theta$ are fixed.
Assume that
\[
    \liminf_{T\to\infty}\mathbb P(\mathcal E_T)>0.
\]
If the penalty level satisfies
\[
    \nu_T\longrightarrow 0,
    \qquad
    \frac{T\nu_T}{\log T}\longrightarrow\infty,
\]
then
\[
    \mathbb P\left(
        \widehat{\mathcal C}_{\widehat\lambda}
        =\mathcal C^0
        \,\middle|\,\mathcal E_T
    \right)
    \longrightarrow 1
    \qquad\text{as }T\to\infty.
\]
\end{proposition}
\noindent
The detailed proof can be consulted in Section \ref{proof:BIC}.

The $\mathrm{BIC}^{+}$  information criterion introduced above, corresponding to  $\nu_T=\log T\log\log T/T,$
satisfies the assumptions of Proposition~\ref{prop:ic-consistency}, while the usual $\mathrm{BIC}$ criterion is not covered. However, from a practical point of view the two criteria show the same cluster recovery property. We discuss numerical differences in more detail  in Section \ref{sec:fused-ou-simulation}. 

\begin{remark}
The proposition above is provided under the assumption that the true clusters appear along the considered regularization path. 
Theorem~\ref{theorem:NonasymptoticGuarantees}
provides sufficient conditions for
$\mathbb P(\mathcal E_T)\to1$.
In particular, in the fixed-dimensional setting,
if $\gamma_T=T^{-1}$ and $\Lambda_T$ contains
$\lambda_T=T^{-s}$ for some $s\in(0,1/2)$,
Corollary~\ref{cor:fixed-dimension} yields
\[
    \mathbb P(\mathcal E_T)
    \geq
    \mathbb P\left(
        \widehat{\mathcal C}_{\lambda_T}
        =\mathcal C^0
    \right)
    \longrightarrow1.
\]
Under these conditions, the partition selected by
$\mathrm{BIC}^{+}$ is therefore consistent, namely,
\[
    \mathbb P\left(
        \widehat{\mathcal C}_{\widehat\lambda}
        =\mathcal C^0
    \right)
    \longrightarrow1.
\]
\end{remark}

\section{Numerical study}
\label{sec:numerical}

We conduct a numerical study to assess the finite-sample
performance of the proposed procedure and illustrate our
theoretical findings. We first consider a balanced cluster
configuration, in which we investigate exact cluster recovery
and the estimation accuracy of the post-clustering refit.
We compare two proposed model selection criteria, BIC and BIC$^+$, showing
that both consistently select the true partition whenever it
appears along the regularization path. We further illustrate
the role of the compatibility condition in determining whether
an interval of regularization parameters allowing for exact
recovery exists. We then turn to the high-dimensional setting
and investigate the agreement between the empirical recovery
probabilities and the asymptotic scaling derived in
Section \ref{sec:discussion}, under both cluster imbalance and mean-field interactions.

\subsection{Cluster recovery and MSE in balanced design}
\label{sec:fused-ou-simulation}
\paragraph{Simulation design.}
We simulate \(dX_t=-A^0X_t\,dt+dW_t\) with \(X_0=0\), where \(W\) is a standard
\(d\)-dimensional Brownian motion. We set
\[
(A^0)_{ij}=\Theta_{\pi(i),\pi(j)},\qquad
 \Theta=\begin{pmatrix}
 1.35 & -0.45 & 0.15\\
 -0.45 & 2.10 & -0.30\\
 0.15 & -0.30 & 1.65
 \end{pmatrix}.
\]
We consider a growing dimension 
$d=10,30,100$, with \textit{balanced} class sizes \((4,3,3)\), \((10,10,10)\)
and \((34,33,33)\) respectively.
For each dimension we simulate 100 independent trajectories. We evaluate each trajectory at 16 horizons
with \(T/d\) ranging from \(12.5\) to \(75\). For fixed interactions, \(T/d\)
reflects the theoretical scaling for cluster consistency up to logarithmic factors.

\paragraph{Regularization path.}
We exploit the equivalent convex clustering formulation
established in Proposition~\ref{prop:agglomeration}. Although our theoretical results are derived under continuous observation, the numerical experiments use discretely sampled trajectories. For a sampling step \(h>0\), we denote the observations by \(X_i:=X_{ih}\), \(i=0,\ldots,n\), where \(n=T/h\). The continuous-time quantities entering the estimation procedure are then approximated by the corresponding discrete sums:
\[
    C_T=\frac{h}{T}\sum_{i=0}^{n-1}X_iX_i^\top,
    \qquad
    D_T=\frac{1}{T}\sum_{i=0}^{n-1}
    (X_{i+1}-X_i)X_i^\top.
\]
For each observation horizon, we fix $\gamma_T=T^{-1}$
and compute the ridge estimator
\[
    \widehat A^{\mathrm{ridge}}
    =-D_T(C_T^\gamma)^{-1},
    \qquad
    C_T^\gamma=C_T+\gamma_T I_d.
\]
Setting
\[
    Y=\widehat A^{\mathrm{ridge}}(C_T^\gamma)^{1/2}
    =-D_T(C_T^\gamma)^{-1/2},
\]
we obtain the regularization path by solving
\[
    \widehat F_\lambda
    =\arg\min_{F\in\mathbb R^{d\times d}}
    \left\{
        \frac12\|F-Y\|_F^2
        +\lambda\sum_{i<j}
        \|F_{i\cdot}-F_{j\cdot}\|_2
    \right\},
\]
and recovering the corresponding drift estimator through
\[
    \widehat A_\lambda
    =\widehat F_\lambda(C_T^\gamma)^{-1/2}.
\]
We solve the above optimization problem by applying the alternating
direction method of multipliers
\cite[Algorithm 1]{chi2015splitting}.
We consider the grid $
    \lambda_j=\lambda_{\mathrm{ fuse}} \cdot (j/100)^2,
    \qquad j=0,\ldots,100$,
where
\[
    \lambda_{\mathrm{fuse}}
    =\frac{1}{d}\max_{i<j}
    \|Y_{i\cdot}-Y_{j\cdot}\|_2
\]
guarantees complete fusion, and $\lambda_0$ corresponds to every unit forming its own cluster.

\paragraph{Partition selection.}
We fix \(\gamma_T=1/T\) and vary \(\lambda\). 
For each distinct partition $\widehat {\mathcal C}_\lambda$ obtained along
the regularization path, we refit the restricted model using
the post-clustering estimator.
Let $\widehat K_\lambda$ denote the number of estimated clusters and
$\widehat H_\lambda$ the corresponding normalized membership
matrix. Then,
\[
    \widehat B_\lambda^{\mathrm{post}}
    =-(\widehat H_\lambda^\top D_T\widehat H_\lambda)
    (\widehat H_\lambda^\top C_T\widehat H_\lambda)^{-1},
\]
and
\[
    \widehat A_\lambda^{\mathrm{post}}
    =\widehat H_\lambda
    \widehat B_\lambda^{\mathrm{post}}
    \widehat H_\lambda^\top.
\]
We consider the criteria
\begin{align}
     \operatorname{BIC}(\lambda) &= 2\mathcal L_T(\widehat A_\lambda^{\mathrm{post}})+\widehat K_\lambda^2 \frac{\log T}{T}, \\
     \operatorname{BIC}^+ (\lambda)&= 2\mathcal L_T(\widehat A_\lambda^{\mathrm{post}})+\widehat K_\lambda^2 \frac{\log T\,\log\log T}{T}.
\end{align}
We evaluate \(\mathcal L_T\) using left-endpoint sums. The refit has \(K_\lambda^2\) free coefficients.

\begin{figure}[!ht]
\centering
\includegraphics[
    width=\linewidth,
    height=8cm,
    keepaspectratio
]{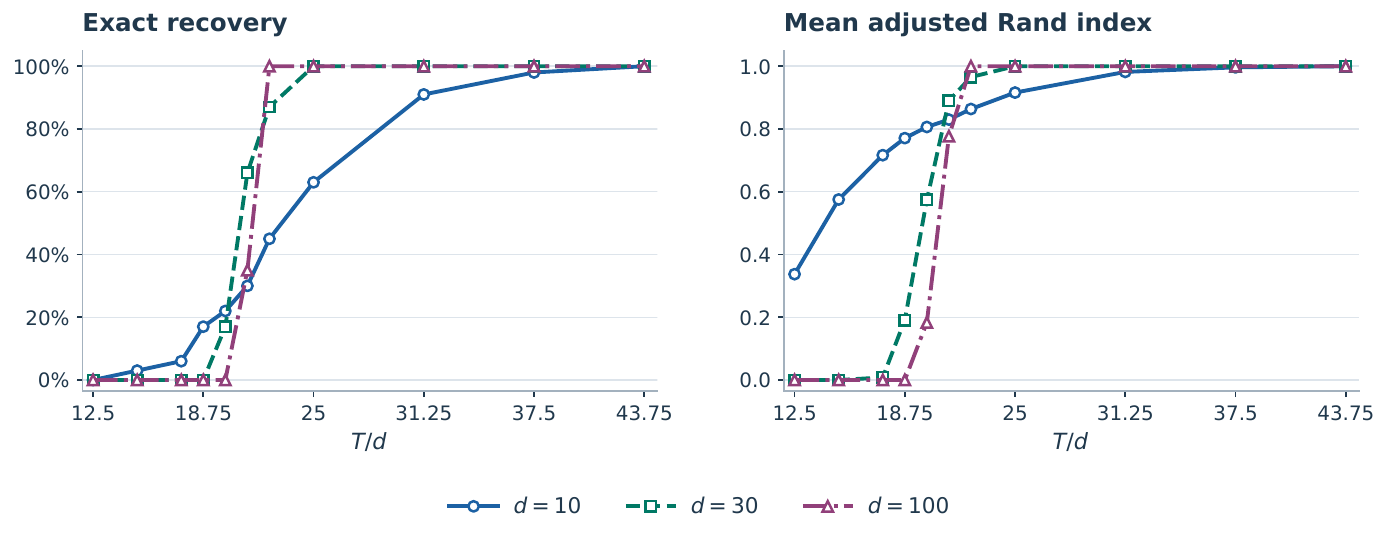}
\caption{Partition recovery as a function of \(T/d\). The curves coincide for BIC and BIC\(^{+}\).}
\label{fig:ou-balanced-recovery}
\end{figure}

\begin{table}[!ht]
\centering
\caption{Exact recovery and mean adjusted Rand index (ARI) over 100 replications.
Both criteria recover the true partition whenever it occurs on the computed path.}
\label{tab:ou-balanced-recovery}
\small\setlength{\tabcolsep}{3pt}\renewcommand{\arraystretch}{1.01}
\begin{tabular*}{\linewidth}{@{\extracolsep{\fill}}rrrrrrr@{}}
\toprule
&\multicolumn{3}{c}{Exact recovery (\%)} &\multicolumn{3}{c}{Mean ARI}\\
\cmidrule(lr){2-4}\cmidrule(l){5-7}
$T/d$ & $d=10$ & $d=30$ & $d=100$ & $d=10$ & $d=30$ & $d=100$ \\
\midrule
12.5 & 0 & 0 & 0 & 0.337 & 0.000 & 0.000 \\
15 & 3 & 0 & 0 & 0.575 & 0.000 & 0.000 \\
17.5 & 6 & 0 & 0 & 0.717 & 0.008 & 0.000 \\
18.75 & 17 & 0 & 0 & 0.771 & 0.191 & 0.000 \\
20 & 22 & 17 & 0 & 0.806 & 0.574 & 0.183 \\
21.25 & 30 & 66 & 35 & 0.830 & 0.890 & 0.777 \\
22.5 & 45 & 87 & 100 & 0.864 & 0.965 & 1.000 \\
25 & 63 & 100 & 100 & 0.916 & 1.000 & 1.000 \\
31.25 & 91 & 100 & 100 & 0.982 & 1.000 & 1.000 \\
37.5 & 98 & 100 & 100 & 0.996 & 1.000 & 1.000 \\
$\geq 43.75$ & 100 & 100 & 100 & 1.000 & 1.000 & 1.000 \\
\bottomrule
\end{tabular*}

\end{table}

Results of the recovery and Adjusted Rand Index are shown in Table
\ref{tab:ou-balanced-recovery} and Figure \ref{fig:ou-balanced-recovery}. 
For \(d=100\), increasing \(T/d\) from \(20\) to \(21.25\) and then to \(22.5\)
raises exact recovery from \(0\%\) to \(35\%\) and then to \(100\%\), suggesting that this example shows a phase transition  in cluster recovery as observation time grows. 
At \(d=10\) the increase is instead more gradual.
With \(\Theta\) fixed, the distance between distinct rows of \(A^0\)
increases with class size.

\begin{figure}[!ht]
\centering
\includegraphics[width=\linewidth]{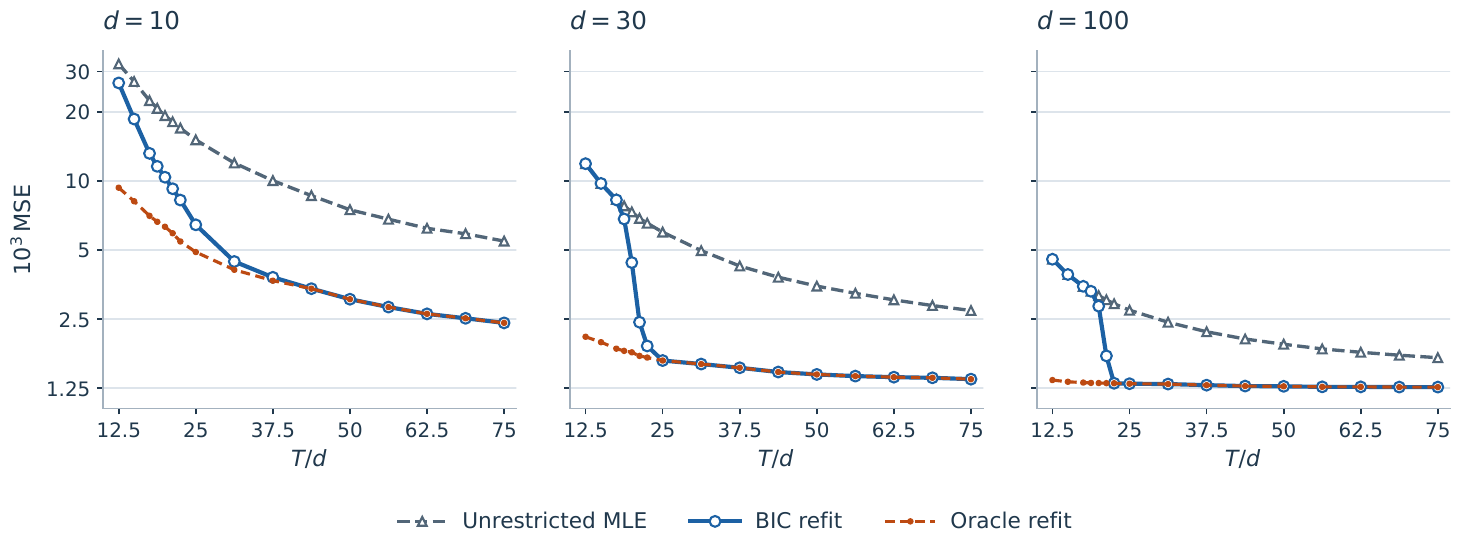}
\caption{Drift MSE on a logarithmic scale. At \(T/d=75\), the BIC refit reduces MSE
relative to the unrestricted estimate by \(56\%\), \(50\%\) and \(26\%\)
for \(d=10,30,100\), respectively.}
\label{fig:ou-balanced-mse}
\end{figure}

\paragraph{Comparison of BIC and BIC\(^{+}\).}
In Table \ref{tab:ou-balanced-estimation} we show the estimated number of clusters and scaled mean squared errors 
$d^{-2}\|\widehat A^{\mathrm{post}}-A^0\|_F^2$, averaged across replications. 
The two criteria give the same exact recovery indicator and ARI in every replication, and in particular, they always selected the true partition whenever available on the regularization path. They may differ otherwise, with 
BIC selecting \(d\) singletons and BIC\(^{+}\) selecting full agglomeration.
(both partitions have ARI zero relative to the true three classes).
For instance, for \(d=100\) and \(T=2.000\), the two criteria disagree in 56 of 100 replications.
The only difference between the two criteria emerges when evaluating refitting MSEs when the true partition is not available in the path. In such cases, the additional \(\log\log T\) factor increases the refitted MSE from \(0.00285\) to
\(0.489\). For \(T/d\geq21.25\), both criteria always select the same partition and show equivalent performance.
The appendix gives the full results.
Results for the post estimator MSE under BIC selection are shown in  Figure \ref{fig:ou-balanced-mse}.

\begin{table}[!ht]
\centering
\caption{Mean number of selected classes and drift MSE at selected horizons.
BIC and BIC\(^{+}\) use the refitted estimates. MLE denotes the unrestricted
estimate and Oracle denotes the refit with the true partition.}
\label{tab:ou-balanced-estimation}
\small\setlength{\tabcolsep}{3pt}\renewcommand{\arraystretch}{1.02}
\begin{tabular*}{\linewidth}{@{\extracolsep{\fill}}rrrrrrrrr@{}}
\toprule
&&&\multicolumn{2}{c}{Mean $\widehat K$} & \multicolumn{4}{c}{$10^3\,\mathrm{MSE}$} \\
\cmidrule(lr){4-5}\cmidrule(l){6-9}
$d$ & $T/d$ & $T$ & BIC & BIC$^{+}$ & BIC & BIC$^{+}$ & MLE & Oracle \\
\midrule
10 & 12.5 & 125 & 8.24 & 8.24 & 26.724 & 26.724 & 32.345 & 9.345 \\
 & 20 & 200 & 5.00 & 5.00 & 10.381 & 10.381 & 19.259 & 6.316 \\
 & 21.25 & 212.5 & 4.76 & 4.76 & 9.247 & 9.247 & 18.094 & 5.915 \\
 & 25 & 250 & 3.87 & 3.87 & 6.438 & 6.438 & 15.095 & 4.899 \\
 & 75 & 750 & 3.00 & 3.00 & 2.407 & 2.407 & 5.469 & 2.407 \\
\midrule
30 & 12.5 & 375 & 30.00 & 1.00 & 11.889 & 877.623 & 11.889 & 2.094 \\
 & 20 & 600 & 15.78 & 15.78 & 4.409 & 4.409 & 7.329 & 1.792 \\
 & 21.25 & 637.5 & 6.60 & 6.60 & 2.424 & 2.424 & 6.867 & 1.729 \\
 & 25 & 750 & 3.00 & 3.00 & 1.650 & 1.650 & 5.983 & 1.650 \\
 & 75 & 2250 & 3.00 & 3.00 & 1.369 & 1.369 & 2.725 & 1.369 \\
\midrule
100 & 12.5 & 1250 & 100.00 & 1.00 & 4.558 & 871.337 & 4.558 & 1.356 \\
 & 20 & 2000 & 85.49 & 30.05 & 2.847 & 488.991 & 3.163 & 1.317 \\
 & 21.25 & 2125 & 28.93 & 28.93 & 1.729 & 1.729 & 3.034 & 1.315 \\
 & 25 & 2500 & 3.00 & 3.00 & 1.308 & 1.308 & 2.735 & 1.308 \\
 & 75 & 7500 & 3.00 & 3.00 & 1.264 & 1.264 & 1.698 & 1.264 \\
\bottomrule
\end{tabular*}
\end{table}

\paragraph{Regularization paths and the empirical oracle interval}

\begin{figure}[!ht]
    \centering
    \includegraphics[width=\linewidth]{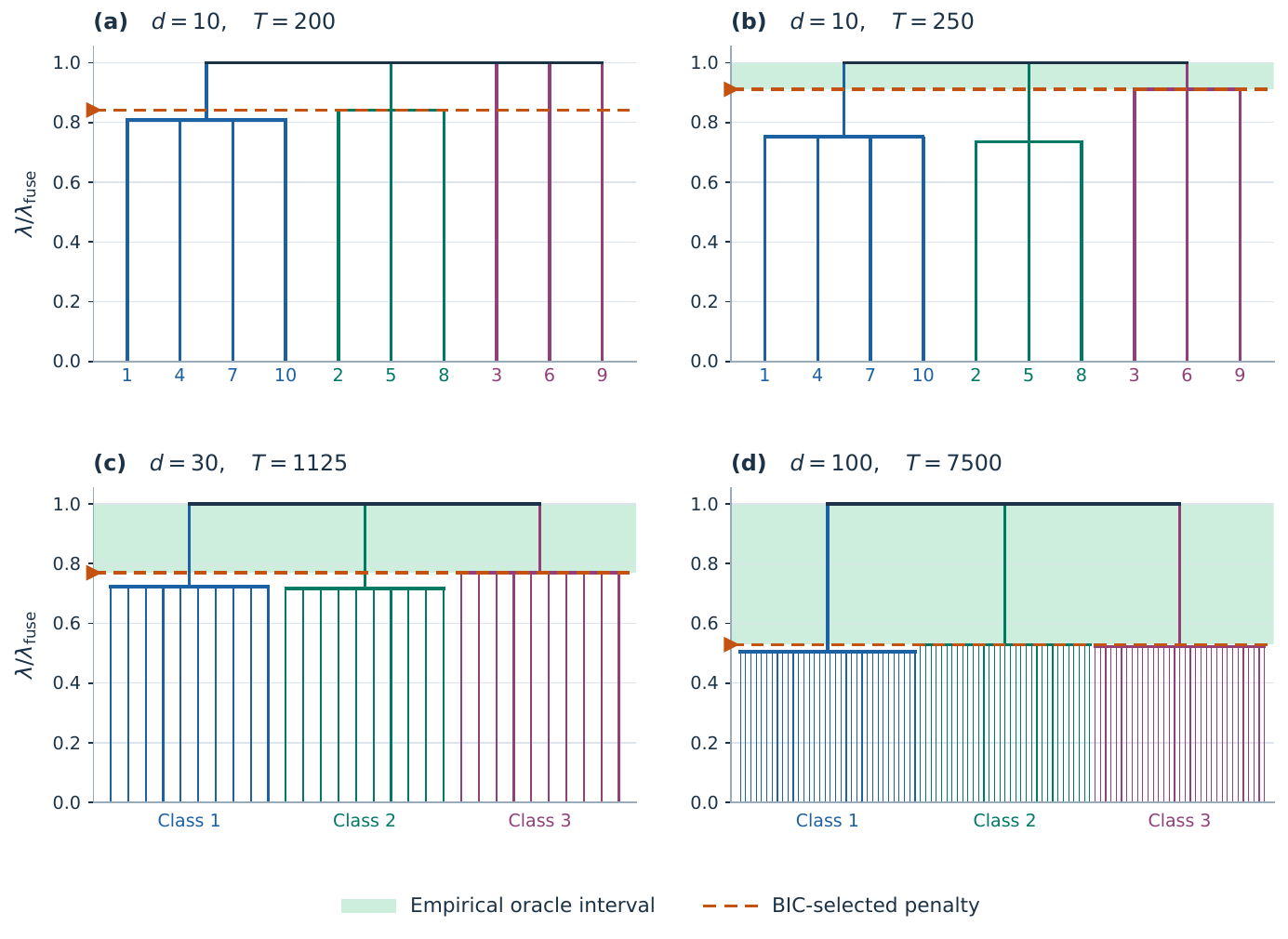}
    \caption{Dendrograms along the regularization path. The branch colors identify
    the three true classes. The shaded band spans the first and last grid values
    that recover the true partition. The dashed line marks the smallest BIC
    minimizer. Panels (a) and (b) use the same trajectory.}
    \label{fig:ou-oracle-trees}
\end{figure}

By the agglomerative property, if two values of \(\lambda\) yield the true
partition, every intermediate value does as well. We call the set of such
values the \emph{empirical oracle interval}, which may be empty.
Figure~\ref{fig:ou-oracle-trees} shows the first replication for each dimension.
To compare merger heights across dimensions, we divide \(\lambda\) by
\(\lambda_{\mathrm{fuse}}\), the smallest grid value at which all agents
form a single class.

For \(d=10\) and \(T=200\), the path jumps from five classes to one.
Agents \(3,6,9\) remain separate until the final merger, so the true partition
never appears. At \(T=250\), these three agents merge before the final
fusion, opening an interval of exact recovery.
The shaded bands illustrate the empirical counterpart of the compatibility condition
\(\rho_T=\lambda_2/\lambda_1<1\), and the widening of the interval
\((\lambda_2,\lambda_1)\) in which exact recovery is possible.

\subsection{High-dimensional scenarios under mean-field scaling and group imbalance}
\label{sec:ou-recovery}
In this experiment, we simulate $ dX_t=-c Z\Theta_* Z^\top X_t\,dt+ dW_t$ from $X_0=0$,
where $Z$ records membership in three groups and
\[
 \Theta_*=\begin{pmatrix}
 0.9&-0.3&0.1\\-0.3&1.4&-0.2\\0.1&-0.2&1.1
 \end{pmatrix}.
\]
In the mean-field design the groups are balanced, $c=1/d$.
In the unbalanced designs, $n_1=\operatorname{round}(d^\beta)$,
$\beta\in\{1/2,1/3\}$, $c=1.5$, indpendently of $d$, and the other two groups split the remaining agents evenly
up to rounding.
As in the previous scenario, we set $\gamma_T=1/T$
and refit the drift for each partition on the fusion path. BIC penalises
a partition with $K$ groups by $K^2\log T$.

\begin{figure}[!htbp]
\centering
\includegraphics[width=.84\linewidth]{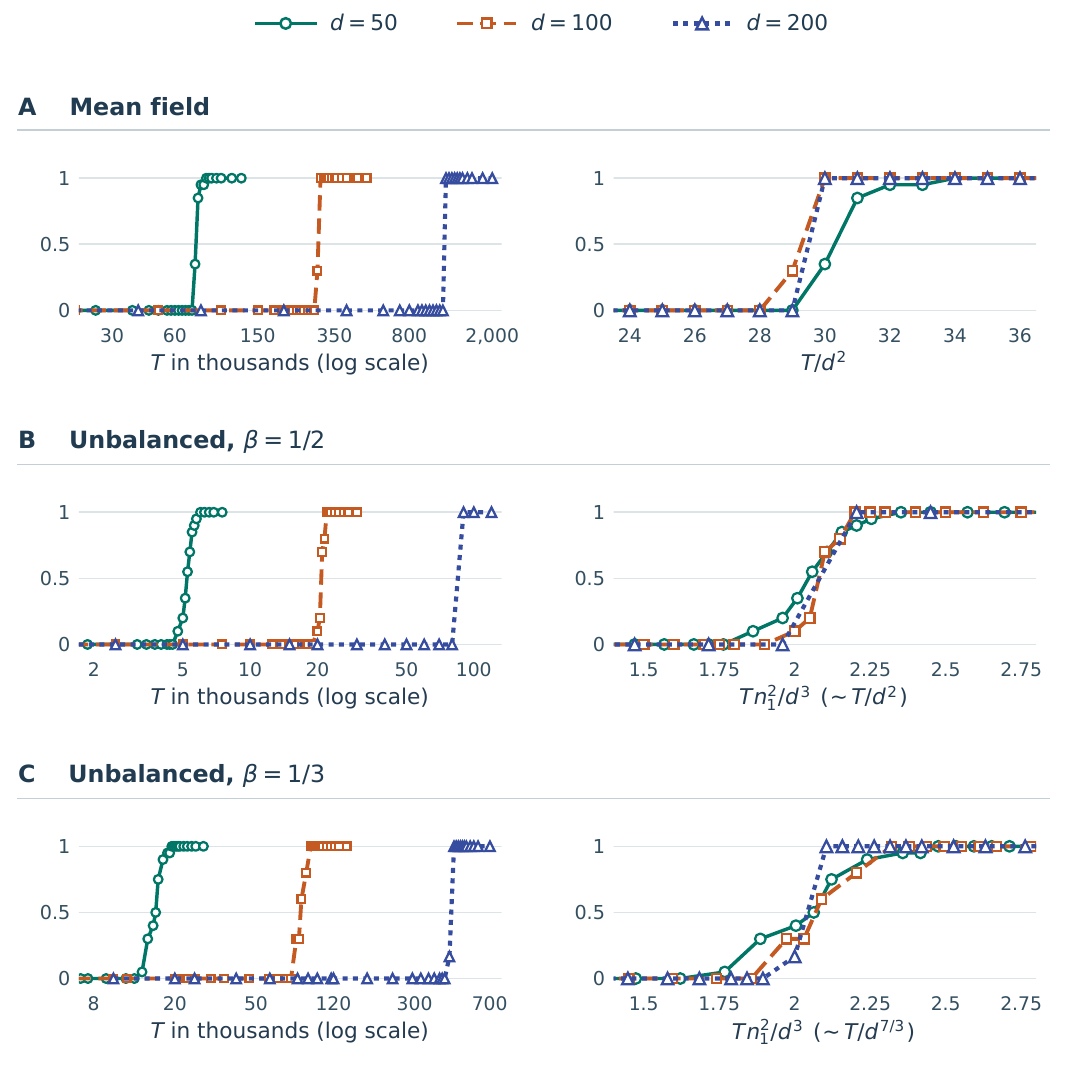}
\caption{Fraction of runs recovering all three groups up to relabelling.
Left panels show $T$ in thousands on a log scale. Right panels use
$T/d^2$ in A and $Tn_1^2/d^3$ in B and C, with the actual group size $n_1$.
Each trajectory is observed at successive horizons.}
\label{fig:ou-recovery}
\end{figure}

Figure~\ref{fig:ou-recovery} shows how the recovery curves align after rescaling, in agreement with the asymptotics obtained in Section \ref{sec:discussion}.
In the mean-field model, the first horizon with at least half the runs successful
was $31d^2$, $30d^2$ and $30d^2$ for $d=50,100,200$, respectively.
At $d=100$, reducing $n_1$ from ten to five increased this horizon from
$21{,}000$ to $83{,}549$. At $T=25{,}000$, all ten runs recovered the ten-agent
group, whereas all ten left the five-agent group as singletons despite a mean
adjusted Rand index of $0.996$ (Table~\ref{tab:ou-unbalanced}).

\begin{table}[!htbp]
  \centering
  \caption[Observation horizons for exact recovery]{Exact recovery of all three groups up to relabelling.
  $T_-$ is the last sampled horizon before the first success,
  $T_{1/2}$ the first with at least half the runs successful, and
  $T_+$ the first with all runs successful at that and every later sampled horizon.
  The corresponding values of $u$ use $T/d^2$ for the mean-field model
  and $T/d^{3-2\beta}$ for unbalanced groups.}
  \label{tab:ou-horizons}
  \small
  \setlength{\tabcolsep}{8pt}
  \renewcommand{\arraystretch}{0.94}
  \resizebox{\linewidth}{!}{%
    \begin{tabular}{@{}lrc r rrr rrr@{}}
    \toprule
    Design & $d$ & Group sizes & $R$ & $T_-$ & $T_{1/2}$ & $T_+$ & $u_-$ & $u_{1/2}$ & $u_+$ \\
    \midrule
    Mean field & $50$ & $(17,17,16)$ & 20 & $72{,}500$ & $77{,}500$ & $85{,}000$ & 29 & 31 & 34 \\
     & $100$ & $(34,33,33)$ & 10 & $280{,}000$ & $300{,}000$ & $300{,}000$ & 28 & 30 & 30 \\
     & $200$ & $(67,67,66)$ & 6 & $1{,}160{,}000$ & $1{,}200{,}000$ & $1{,}200{,}000$ & 29 & 30 & 30 \\
    \midrule
    $\beta=1/2$ & $50$ & $(7,22,21)$ & 20 & $4{,}500$ & $5{,}250$ & $6{,}000$ & 1.8 & 2.1 & 2.4 \\
     & $100$ & $(10,45,45)$ & 10 & $19{,}000$ & $21{,}000$ & $22{,}000$ & 1.9 & 2.1 & 2.2 \\
     & $200$ & $(14,93,93)$ & 6 & $80{,}000$ & $90{,}000$ & $90{,}000$ & 2 & 2.25 & 2.25 \\
    \midrule
    $\beta=1/3$ & $50$ & $(4,23,23)$ & 20 & $12{,}664$ & $16{,}118$ & $19{,}341$ & 1.38 & 1.75 & 2.1 \\
     & $100$ & $(5,48,47)$ & 10 & $74{,}265$ & $83{,}549$ & $92{,}832$ & 1.6 & 1.8 & 2 \\
     & $200$ & $(6,97,97)$ & 6 & $421{,}059$ & $467{,}843$ & $467{,}843$ & 1.8 & 2 & 2 \\
    \bottomrule
    \end{tabular}%
  }
\end{table}

\noindent
Complete numerical results are shown in Tables~\ref{tab:ou-unbalanced} and~\ref{tab:ou-mean-field}, in the Appendix.

\paragraph{Conclusion and future work.}
In this paper, we studied the recovery of latent groups from a single
trajectory of a system of linearly interacting diffusions. The proposed
method identifies the number of groups and the membership of each agent,
and a post-clustering step then estimates the low-dimensional matrix that
encodes their interactions, with non-asymptotic guarantees for both steps.
Our results indicate that convex clustering is a promising approach to
unsupervised learning for interacting systems, and to drift estimation in
high dimension when the agents share a common group structure.

However, several important questions remain open. First, our analysis is carried out in continuous time, while most real systems
are only observed at discrete times. Bridging this gap is not straightforward, as already seen for Lasso estimation in
\cite{amorino2025sampling}, and understanding how sampling affects the exact recovery of the groups would bring the method one step closer to applications.

Another natural direction is to go beyond linear interactions and consider interacting  systems of the form
\[
dX^i_t=-\frac1d\sum_{j\neq i}
k_{\pi(i)\pi(j)}\big(X^i_t-X^j_t\big)\,dt+dW^i_t,
\]
where the kernel $k_{ab}$ may be nonlinear and depends on the groups of
the two agents. If
$k_{ab}=\sum_{m=1}^p\Theta^{(m)}_{ab}\varphi_m$ for known basis functions
$\{\varphi_m\}_{m=1}^p$, the drift remains linear in the coefficient
matrices $A^{(m)}=Z\Theta^{(m)}Z^\top$, which all share the same latent
partition. This suggests extending the group fusion approach to estimate
them jointly, although the theoretical analysis is far from
straightforward and is left for future research.

Finally, we believe that it would be very interesting to study interacting systems driven by other types of noise, incorporating features such as memory, jumps or heavy tails. Natural examples are fractional Brownian motion and L\'evy processes. This would open the door to a wider range of applications, although the extension of our results to these settings is not trivial.

\section{Proofs}\label{sec:proofs}
\subsection{Proof of Theorem \ref{theorem:OracleClusterConsistency}}\label{proof:OracleClusterCOnsistency}
\begin{proof}
The proof follows a primal-dual witness argument and we will proceed in two steps. First, we consider the minimizer of \eqref{eq:estimator} restricted to an oracle parameter space, which we refer to as the oracle estimator, and show that it exactly recovers the true clustering. Second, we prove that the oracle estimator also satisfies the KKT conditions of the unrestricted optimization problem. Finally, by convexity and uniqueness of the minimizer, this establishes that the oracle estimator coincides with the proposed estimator, thereby yielding the desired exact recovery property. \\
\textbf{Step 1}: Recall that
\[ \mathcal C^0=\{C_1,\ldots,C_K\} \]
denotes the true row partition of $A^0$, with  $A^0_{i\cdot}=\alpha_k^0$, $i\in C_k$,
where $\alpha_k^0\in\mathbb R^d$ denotes the common row associated with cluster $C_k$. We define the oracle parameter space
\begin{equation}
    \mathcal M_{\mathcal C^0} := \left\{ A\in\mathbb R^{d\times d}: A_{i\cdot}=A_{j\cdot} \text{ whenever } i,j\in C_k,\ k=1,\ldots,K \right\}.
\end{equation}
We point out that every matrix $A\in\mathcal M_{\mathcal C^0}$ is completely determined by cluster representatives
\[ \alpha_1,\ldots,\alpha_K\in\mathbb R^d, \]
through the identification
\[ A_{i\cdot}=\alpha_k,\qquad i\in C_k. \]\\
Next, we define the oracle estimator as
\begin{equation}\label{OracleEstimator}
    \widetilde A\in \argmin{A\in\mathcal M_{\mathcal C^0}}Q_T(A). 
\end{equation}
Using the quadratic representation of the likelihood \eqref{likelihood} and the fact that all rows within the same cluster are equal, the minimization problem \eqref{OracleEstimator}  can be written as
\begin{equation}
(\widetilde\alpha_1,\ldots,\widetilde\alpha_K) \in \argmin{\alpha_1,\ldots,\alpha_K \in \R^d}q_T(\alpha), 
\end{equation}  with 
\begin{equation}
\begin{aligned}
    q_T(\alpha)= \sum_{k=1}^K \left\{ \frac{n_k}{2} (\alpha_k-\alpha_k^0)^\top C_T(\alpha_k-\alpha_k^0) + n_k(\alpha_k-\alpha_k^0)^{\top}\overline\xi_{T,k} + \frac{\gamma_Tn_k}{2}\|\alpha_k\|_2^2 \right\}\\
+ \lambda_T\sum_{k<\ell} n_kn_\ell \|(C_T^\gamma)^{1/2}(\alpha_k-\alpha_\ell)\|_2.
\end{aligned}
\end{equation}
where we identify
\[ \widetilde A_{i\cdot}=\widetilde\alpha_k,\qquad i\in C_k. \]
Since the oracle estimator is constrained to belong to $\mathcal M_{\mathcal C^0}$, to prove that it recovers the true partition, it is sufficient to show that it does not merge two distinct true clusters.\\
For every $k\neq\ell$,
\[ \|\widetilde\alpha_k-\widetilde\alpha_\ell\|_2
\geq \|\alpha_k^0-\alpha_\ell^0\|_2 - \|\widetilde\alpha_k-\alpha_k^0\|_2 - \|\widetilde\alpha_\ell-\alpha_\ell^0\|_2.\]
By \cref{ass:minimum-separation}, we therefore obtain
\[
\|\widetilde\alpha_k-\widetilde\alpha_\ell\|_2
\geq
\Delta_{\min}
-2\max_{1\leq r\leq K}
\|\widetilde\alpha_r-\alpha_r^0\|_2.
\]
Consequently, it is sufficient to establish
\begin{equation}\label{eq:separationcondition}
\max_{1\leq k\leq K}
\|\widetilde\alpha_k-\alpha_k^0\|_2
<\frac{\Delta_{\min}}2.
\end{equation}
Since $\widetilde A$ minimizes $Q_T$ over $\mathcal M_{\mathcal C^0}$,
the KKT optimality conditions imply that, for each
$k=1,\ldots,K$,
\begin{equation}\label{eq:oracle-kkt}
C_T(\widetilde\alpha_k-\alpha_k^0)
+\overline \xi_{T,k}
+\gamma_T\widetilde\alpha_k
+\lambda_T\sum_{\ell\neq k}n_\ell (C_T^\gamma)^{1/2}\widetilde u_{k\ell}
=0,
\end{equation}
where $\widetilde u_{k\ell}$ denotes a subgradient associated with
the fusion penalty between clusters $k$ and $\ell$. More precisely, for $k\neq\ell$, the subgradients satisfy
\[
\widetilde u_{k\ell}\in
\begin{cases}
\displaystyle
\frac{(C_T^\gamma)^{1/2}(\widetilde\alpha_k-\widetilde\alpha_\ell)}
{\|(C_T^\gamma)^{1/2}(\widetilde\alpha_k-\widetilde\alpha_\ell)\|_2}
,
& \text{if } \widetilde\alpha_k\neq\widetilde\alpha_\ell,\\[1.2em]
\{u\in\mathbb R^d:\|u\|_2\leq 1\}
& \text{if } \widetilde\alpha_k=\widetilde\alpha_\ell,
\end{cases}
\]
with $\widetilde u_{\ell k}=-\widetilde u_{k\ell}$. Recalling that $C_T^\gamma=C_T+\gamma_T I_d$ is positive definite,  we can rewrite the
optimality conditions \eqref{eq:oracle-kkt} as
\begin{equation}\label{eq:rewriteKKT1}
\widetilde\alpha_k-\alpha_k^0
= -(C_T^\gamma)^{-1}\overline\xi_{T,k}
-\gamma_T (C_T^\gamma)^{-1}\alpha_k^0
-\lambda_T\sum_{\ell\neq k}n_\ell (C_T^\gamma)^{-1/2}\widetilde u_{k\ell}.
\end{equation}
Taking norms in \eqref{eq:rewriteKKT1}, we obtain
\begin{equation}
\|\widetilde\alpha_k-\alpha_k^0\|_2
\leq \|(C_T^\gamma)^{-1}\overline\xi_{T,k}\|_2
+\gamma_T\|(C_T^\gamma)^{-1}\alpha_k^0\|_2
+\lambda_T\sum_{\ell\neq k}
n_\ell\|(C_T^\gamma)^{-1/2}\widetilde u_{k\ell}\|_2.
\end{equation}
Using that $(C_T^\gamma)^{-1}\overline\xi_{T,k}
=(C_T^\gamma)^{-1/2}[(C_T^\gamma)^{-1/2}\overline\xi_{T,k}],$
together with $\|\widetilde u_{k\ell}\|_2\leq1$ and
$\sum_{\ell\neq k}n_\ell=d-n_k$, we conclude that, on $\mathcal B_3$,
\[
\|\widetilde\alpha_k-\alpha_k^0\|_2
\leq
\frac{\|(C_T^\gamma)^{-1/2}\overline\xi_{T,k}\|_2}{\sqrt{c_0}}
+\frac{\gamma_T}{c_0}\|\alpha_k^0\|_2
+\frac{\lambda_T(d-n_k)}{\sqrt{c_0}}.
\]
Hence, on $\mathcal B_1\cap\mathcal B_3$, \eqref{eq:separationcondition} is satisfied and  for every $k\neq\ell$,
\[ \|\widetilde\alpha_k-\widetilde\alpha_\ell\|_2>0. \]
Therefore, on $\mathcal B_1\cap\mathcal B_3$ the oracle estimator neither splits a true cluster nor merges two distinct true clusters, and
\begin{equation}\label{conclusionStep1}
    \widetilde{\mathcal C}=\mathcal C^0 
\end{equation}

\textbf{Step 2}: We show that the oracle estimator also satisfies
the KKT optimality conditions of the unrestricted optimization
problem. Throughout this step, we work on the event
$\mathcal B_1\cap\mathcal B_3$. By Step 1, the oracle estimator
recovers the true partition, so that
\begin{equation}\label{eq:lineasDiferentes}
\widetilde\alpha_k\neq\widetilde\alpha_\ell,
\qquad k\neq\ell.
\end{equation}
Fix $i\in C_k$. The KKT condition of the unrestricted problem,
evaluated at $\widetilde A$, reads
\begin{equation}\label{eq:unrestricted-kkt}
C_T(\widetilde A_{i\cdot}-A^0_{i\cdot})
+\xi_{T,i}
+\gamma_T\widetilde A_{i\cdot}
+\lambda_T\sum_{j\neq i}(C_T^\gamma)^{1/2}u_{ij}
=0,
\end{equation}
where $u_{ji}=-u_{ij}$ and the subgradients satisfy
\[
u_{ij}\in
\begin{cases}
\displaystyle
\frac{(C_T^\gamma)^{1/2}(\widetilde A_{i\cdot}-\widetilde A_{j\cdot})}
{\|(C_T^\gamma)^{1/2}(\widetilde A_{i\cdot}-\widetilde A_{j\cdot})\|_2},
& \text{if } \widetilde A_{i\cdot}\neq\widetilde A_{j\cdot},\\[1.2em]
\left\{u\in\mathbb R^d:\|u\|_2\leq 1\right\},
& \text{if } \widetilde A_{i\cdot}=\widetilde A_{j\cdot}.
\end{cases}
\]
Since $i\in C_k$, we can decompose the sum in
\eqref{eq:unrestricted-kkt} as
\[
\sum_{j\neq i}(C_T^\gamma)^{1/2}u_{ij}
=
\sum_{\substack{j\in C_k\\j\neq i}}(C_T^\gamma)^{1/2}u_{ij}
+
\sum_{\ell\neq k}\sum_{j\in C_\ell}(C_T^\gamma)^{1/2}u_{ij}.
\]
Now, note that for $j\in C_\ell$, with $\ell\neq k$, since \eqref{eq:lineasDiferentes} holds,  the subgradient is uniquely determined and satisfies
\[
u_{ij}
=
\frac{(C_T^\gamma)^{1/2}(\widetilde\alpha_k-\widetilde\alpha_\ell)}
{\|(C_T^\gamma)^{1/2}(\widetilde\alpha_k-\widetilde\alpha_\ell)\|_2}
=\widetilde u_{k\ell}.
\]
Consequently, \eqref{eq:unrestricted-kkt} can be written as 
\begin{equation}\label{eq:unrestricted-kkt-cluster}
C_T(\widetilde\alpha_k-\alpha_k^0)
+\xi_{T,i}
+\gamma_T\widetilde\alpha_k
+\lambda_T\sum_{\substack{j\in C_k\\j\neq i}}
(C_T^\gamma)^{1/2}u_{ij}
+\lambda_T\sum_{\ell\neq k}n_\ell
(C_T^\gamma)^{1/2}\widetilde u_{k\ell}
=0.
\end{equation}
On the other hand, since $\widetilde A$ minimizes the oracle
objective, it satisfies the oracle optimality condition
\eqref{eq:oracle-kkt}.
Subtracting \eqref{eq:oracle-kkt} from
\eqref{eq:unrestricted-kkt-cluster}, we obtain
\begin{equation}\label{eq:within-cluster-kkt}
\lambda_T\sum_{\substack{j\in C_k\\j\neq i}}
(C_T^\gamma)^{1/2}u_{ij}
=-(\xi_{T,i}-\overline\xi_{T,k}),
\qquad i\in C_k.
\end{equation}
Since
\[
\xi_{T,i}-\overline\xi_{T,k}
=\frac{1}{n_k}
\sum_{\substack{j\in C_k\\j\neq i}}
(\xi_{T,i}-\xi_{T,j}),
\]
the subgradients can be expressed as
\begin{equation}\label{eq:within-cluster-subgradients}
u_{ij}
=-\frac{1}{\lambda_T n_k}
(C_T^\gamma)^{-1/2}(\xi_{T,i}-\xi_{T,j}),
\qquad i,j\in C_k,\quad i\neq j.
\end{equation}
We show that vectors in
\eqref{eq:within-cluster-subgradients} are admissible subgradients under $\mathcal{B}_2$. By definition,
$u_{ji}=-u_{ij}$. Moreover, since $i,j \in C_k$, admissibility requires
\[
\|(C_T^\gamma)^{-1/2}(\xi_{T,i}-\xi_{T,j})\|_2
\leq \lambda_T n_k,
\qquad i,j\in C_k,\quad i\neq j,
\]
which holds on $\mathcal B_2$.\\
Therefore, on $\mathcal B_1\cap\mathcal B_2\cap\mathcal B_3$, the KKT conditions of the unrestricted problem are satisfied and 
\[
0\in\partial Q_T(\widetilde A).
\]
Finally, since \(Q_T\) is strictly convex, \(\widetilde A\) is the unique global minimizer of \(Q_T\), yielding
\[
\widetilde A = \widehat A.
\]
Combining this identity with the exact recovery property
established in \eqref{conclusionStep1} completes the proof. 
\end{proof}

\subsection{Orthogonal decomposition and preliminary bound}

\subsubsection{Orthogonal decomposition of the process}\label{section:decomp}
The low-rank structure of the drift matrix $A^0$ makes the analysis of the empirical covariance matrix $C_T$ particularly challenging.
Indeed, the interaction matrix of the system has rank \(K<d\). Consequently, the process exhibits a non-ergodic behaviour. 
This fact fundamentally distinguishes our setting from the classical inference theory for ergodic stochastic differential equations, where the empirical covariance matrix typically converges to a deterministic positive-definite limit \(C_\infty\).

To address this difficulty, we adopt a block decomposition inspired by \cite{WNEN2026}. While the drift matrix in our setting is not necessarily symmetric, its clustering structure allows us to construct an orthogonal decomposition of the process.
Recall from \eqref{eq:reduced-drift} that 
\[A^0=HBH^\top,\]
where the columns of $H$ form an orthonormal basis of $\operatorname{Im}(Z)$.
Completing $H$ with an orthonormal basis $H_\perp$ of $\operatorname{Im}(Z)^\perp$, we obtain the orthogonal matrix $O=(H,H_\perp)$ satisfying
\[
O^\top A^0O=\begin{pmatrix}B&0\\0&0\end{pmatrix}.
\]
Using this orthonormal matrix, we introduce the rotated process
\[
Y_t=O^\top X_t=\begin{pmatrix}U_t\\V_t\end{pmatrix},
\]
and obtain as in \eqref{eq:reduced-ou} that
\[
dU_t=-BU_t\,dt+dW_t^{(1)},\qquad dV_t=dW_t^{(2)},
\]
where $W^{(1)}$ and $W^{(2)}$ are independent Brownian motions.
Since $O$ is orthogonal and $X_0=0$, the processes $U$ and $V$ are independent. 
Under this decomposition, $U$ encodes the $K$ stable directions, while $V$ contains the $d-K$ purely Brownian directions.  We point out that the coordinates of $U$ are not necessarily independent, since $B$ is not assumed to be diagonal.

The corresponding empirical covariance matrix admits the block decomposition
\begin{equation}\label{eq:covariance-decomposition}
\widetilde C_T:=O^\top C_TO=\begin{pmatrix}S_T&R_T\\R_T^\top&Q_T\end{pmatrix},
\end{equation}
where
\begin{equation}\label{eq:blocks}
    S_T=\frac1T\int_0^T U_tU_t^\top\,dt,\qquad R_T=\frac1T\int_0^T U_tV_t^\top\,dt,\qquad Q_T=\frac1T\int_0^T V_tV_t^\top\,dt.
\end{equation}
are what we will refer to as the stable, Brownian and  mixed block respectively. 

\subsubsection{Determinant bound}

This decomposition allows us to account separately for the contributions of the stable and Brownian directions to the determinant of the regularized empirical covariance matrix. 
The following lemma will be used in the control of both $\mathcal B_1$ and $\mathcal B_2$.

\begin{lemma}\label{lem:determinant}
Consider  \cref{assump:B}. Then, for $K\geq 2$,
\[ \E[\det\!\left(I_d+\gamma_T^{-1}C_T\right)^{1/2}] \leq \left(1+\frac{c_KM^2}{2\mu\gamma_T}\right)^{K/2} \left(1+\frac{T}{2\gamma_T}\right)^{(d-K)/2}, \]
where $c_K:=\left(\E|Z|^K\right)^{2/K}$, $Z\sim\mathcal N(0,1)$
\end{lemma}
\begin{proof}
Applying the bloc decomposition \eqref{eq:covariance-decomposition}, we have since $O$ is orthogonal,
\[
\det\!\left(I_d+\gamma_T^{-1}C_T\right)=\det\!\left(I_d+\gamma_T^{-1}\widetilde C_T\right).
\]
By the Hadamard--Fischer inequality,
\[
\det\!\left(I_d+\gamma_T^{-1}\widetilde C_T\right)\leq \det\!\left(I_K+\gamma_T^{-1}S_T\right)\det\!\left(I_{d-K}+\gamma_T^{-1}Q_T\right).
\]
Since $U$ and $V$ are independent, $S_T$ and $Q_T$ are independent, and therefore
\[
\E[\det\!\left(I_d+\gamma_T^{-1}C_T\right)^{1/2}]\leq \E[\det\!\left(I_K+\gamma_T^{-1}S_T\right)^{1/2}] \; \E[\det\!\left(I_{d-K}+\gamma_T^{-1}Q_T\right)^{1/2}].
\]
We first treat the Brownian block. By Hadamard's inequality,
\[
\E[\det\!\left(I_{d-K}+\gamma_T^{-1}Q_T\right)^{1/2}] \leq \E\prod_{j=1}^{d-K}\left(1+\gamma_T^{-1}Q_{T,jj}\right)^{1/2}.
\]
The coordinates of $V$ are independent, hence the variables $Q_{T,jj}$ are independent and
\[
\E[\det\!\left(I_{d-K}+\gamma_T^{-1}Q_T\right)^{1/2}] \leq \prod_{j=1}^{d-K}\E\left(1+\gamma_T^{-1}Q_{T,jj}\right)^{1/2}.
\]
Using the concavity of $x\mapsto x^{1/2}$ and
\[
\E [Q_{T,jj}]=\frac1T\int_0^T t\,dt=\frac T2,
\]
we obtain
\[
\E[\det\!\left(I_{d-K}+\gamma_T^{-1}Q_T\right)^{1/2}] \leq \left(1+\frac{T}{2\gamma_T}\right)^{(d-K)/2}.
\]

We now turn to the stable block. The coordinates of $U$ are not independent, so we replace the coordinate-wise factorization used in Proposition~5.3 of \cite{WNEN2026} by Hölder's inequality. By Hadamard,
\[
\E[\det\!\left(I_K+\gamma_T^{-1}S_T\right)^{1/2}] \leq \E\prod_{i=1}^K\left(1+\gamma_T^{-1}S_{T,ii}\right)^{1/2}.
\]
Hence, by Hölder with exponent $K$,
\[
\E[\det\!\left(I_K+\gamma_T^{-1}S_T\right)^{1/2}] \leq \prod_{i=1}^K\left[\E\left(1+\gamma_T^{-1}S_{T,ii}\right)^{K/2}\right]^{1/K}.
\]
By It\^o's isometry and Assumption~\ref{assump:B}, for every $i\in\{1,\ldots,K\}$,
\[
\Var(U_t^i)=\int_0^t\|e^{-B^\top(t-s)}e_i\|_2^2\,ds\leq M^2\int_0^t e^{-2\mu(t-s)}\,ds\leq\frac{M^2}{2\mu}.
\]
For $p=K/2$, Jensen's inequality gives
\[
S_{T,ii}^p\leq \frac1T\int_0^T |U_t^i|^{2p}dt.
\]
Since $U_t^i$ is centered Gaussian,
\[
\E|U_t^i|^{K}\leq \Bigl(\frac{M^2}{2\mu} \Bigr)^{K/2} \E|Z|^{K},
\]
where $Z\sim\mathcal N(0,1)$. Therefore, defining $c_K:=\left(\E|Z|^K\right)^{2/K}$, we obtain
\[
\|S_{T,ii}\|_{L^{K/2}}\leq c_K \frac{M^2}{2\mu}.
\]
By Minkowski's inequality,
\[
\left[\E\left(1+\gamma_T^{-1}S_{T,ii}\right)^{K/2}\right]^{2/K}\leq 1+\frac{c_K}{\gamma_T} \frac{M^2}{2\mu}.
\]
Consequently,
\[
\E[\det\!\left(I_K+\gamma_T^{-1}S_T\right)^{1/2}] \leq \left(1+\frac{c_KM^2}{2\mu\gamma_T}\right)^{K/2}.
\]
Combining the bounds on the two blocks yields
\[
\E[\det\!\left(I_d+\gamma_T^{-1}C_T\right)^{1/2}]\leq \left(1+\frac{c_KM^2}{2\mu\gamma_T}\right)^{K/2}\left(1+\frac{T}{2\gamma_T}\right)^{(d-K)/2}.
\]
\end{proof}

\subsection{Control of $\mathcal B_1$.}
Let us recall the set $\mathcal{B}_1$
\begin{equation}
   \mathcal B_1 = \left\{ \max_{1\leq k\leq K} \left[ \frac{\|(C_T^\gamma)^{-1/2}\overline\xi_{T,k}\|_2}{\sqrt{c_0}} + \frac{\gamma_T}{c_0}\|\alpha_k^0\|_2 +
\frac{\lambda_T(d-n_k)}{\sqrt{c_0}} \right]
< \frac{\Delta_{\min}}2 \right\}.
\end{equation}
The next proposition provides a non-asymptotic control of $\mathcal{B}_1$.
\begin{proposition}\label{Prop:control-B1}
Let
\[
A_{\max}:=\max_{1\leq k\leq K}\|\alpha_k^0\|_2,\qquad n_{\min}:=\min_{1\leq k\leq K}n_k.
\]
Assume that
\begin{equation}\label{eq:B1assump_gamma_lambda}
    \gamma_T<\frac{c_0\Delta_{\min}}{6A_{\max}},\qquad \lambda_T<\frac{\sqrt{c_0}\Delta_{\min}}{6(d - n_{\min})}.
\end{equation}
and for any $\delta_1 \in (0,1)$
\begin{equation}
T\geq
\frac{144m}{n_{\min}c_0\Delta_{\min}^2}
\left(
\frac{1}{4}\Psi_T(\gamma_T)
+\log\left(\frac{K}{\delta_1}\right)
\right).
\end{equation}
Then
\begin{equation}
\P(\mathcal B_1) \geq 1 -  \delta_1
\end{equation}
\end{proposition}
\begin{proof}
Let us define 
\begin{equation}
\begin{aligned}
\mathcal{B}_1^1
&= \left\{
\max_{1\leq k\leq K}
\|(C_T^\gamma)^{-1/2}\bar\xi_{T,k}\|_2
< \frac{\sqrt{c_0}\Delta_{\min}}{6}
\right\},\\[0.3em]
\mathcal{B}_1^2
&= \left\{
\gamma_T\max_{1\leq k\leq K}
\|\alpha_k^0\|_2
< \frac{c_0\Delta_{\min}}{6}
\right\},\\[0.3em]
\mathcal{B}_1^3
&= \left\{
\lambda_T\max_{1\leq k\leq K}
(d-n_k)
< \frac{\sqrt{c_0}\Delta_{\min}}{6}
\right\},
\end{aligned}
\end{equation}
such that $\mathcal{B}_1^1 \cap \mathcal{B}_1^2 \cap\mathcal{B}_1^3 \subseteq\mathcal{B}_1.$
Choosing \(\gamma_T\) and \(\lambda_T\) satisfying \eqref{eq:B1assump_gamma_lambda}, we obtain
\begin{equation}\label{eq:B1eq3}
\P(\mathcal{B}_1^2)=\P(\mathcal{B}_1^3)=1.
\end{equation}
It remains to control $\P((\mathcal B_1^1)^c)$.

Let us define $Z_{T,k} := \|(C_T^\gamma)^{-1/2}\overline\xi_{T,k}\|_2.$ and we note that  $Z_{T,k}^2 = \overline{\xi}_{T,k}^{\top}(C_T^\gamma)^{-1}\overline\xi_{T,k}.$
Let us denote 
\[ M_{T,k} := \sum_{i\in C_k}\int_0^T X_t\,dW_{t}^i. \]
Since the Brownian motions \((W_{t}^i)_{i\in C_k}\) are independent, its matrix-valued quadratic variation is
\[ \langle M_{\cdot,k}\rangle_T =\sum_{i\in C_k} \int_0^T X_tX_t^\top dt =n_k\int_0^T X_tX_t^\top dt =n_kT C_T\]
and the cluster-wise noise term can be expressed as 
\[ \bar\xi_{T,k} = \frac{1}{n_kT}M_{T,k}. \]
To control the probability of $\mathcal{(B}_1^1)^c$, we proceed to use the concentration inequality established in Theorem 1 in \cite{DeLaPena2009}. Following the notation of the theorem, we set $A = M_{T,k}$ and $C = n_kT C_T$. Then, for any $V \in \R^{d \times d}$ positive definite matrix we have that
\begin{equation}\label{eq:B1eq1}
    \mathbb{E}\left[\exp\left({\frac{1}{4}A^\top(C+V)^{-1}A}\right)\right] \leq \mathbb{E}\left[\det(I_d+V^{-1}C)^{1/2}\right]^{1/2}.
\end{equation}
Choosing  $V= n_kT\gamma_T I_d$, it leads that  
\begin{equation}\label{eq:B1eq2}
A^\top(C+V)^{-1}A =\frac{1}{n_kT}M_{T,k}^\top (C_T^\gamma)^{-1}M_{T,k}=n_kT Z_{T,k}^2,
\end{equation}
and combining \eqref{eq:B1eq1} and \eqref{eq:B1eq2},  we obtain that 
\begin{equation}
\E\left[ \exp\left(\frac{n_kT}{4}Z_{T,k}^2\right) \right]
\leq \E\left[ \det\left(I_d+\gamma_T^{-1}C_T\right)^{1/2} \right]^{1/2}.
\end{equation}
Since $V^{-1}C = \gamma_T^{-1}C_T$, for every $x>0$,
\[
\begin{aligned}
\P(Z_{T,k}\geq x)
&=\P\left( \exp\left(\frac{n_kT}{4}Z_{T,k}^2\right) \geq \exp\left(\frac{n_kT}{4}x^2\right) \right)\\
&\leq \exp\left(-\frac{n_kT x^2}{4}\right) \E\left[ \exp\left(\frac{n_kT}{4}Z_{T,k}^2\right) \right]\\
&\leq \exp\left(-\frac{n_kT x^2}{4}\right) \E\left[ \det\left(I_d+\gamma_T^{-1}C_T\right)^{1/2} \right]^{1/2}.
\end{aligned}
\]
Hence, for every cluster \(C_k\) and every \(x>0\),
\begin{equation}
\P(\|(C_T^\gamma)^{-1/2}\overline\xi_{T,k}\|_2 \geq x)
\leq \exp\left(-\frac{n_kT x^2}{4}\right) \E\left[ \det\left(I_d+\gamma_T^{-1}C_T\right)^{1/2} \right]^{1/2}.
\end{equation}
Then,
\begin{align}
\P((\mathcal B_1^1)^c)
&\leq \sum_{k=1}^K\P\left(Z_{T,k}\geq\frac{\sqrt{c_0}\Delta_{\min}}{6}\right)\\
&\leq \Bigl(\E[\det(I_d+\gamma_T^{-1}C_T)^{1/2}]\Bigr)^{1/2}\sum_{k=1}^K\exp\left(-\frac{n_kTc_0\Delta_{\min}^2}{144}\right)\\
&\leq K\Bigl(\E[\det(I_d+\gamma_T^{-1}C_T)^{1/2}]\Bigr)^{1/2}\exp\left(-\frac{n_{\min}Tc_0\Delta_{\min}^2}{144}\right).
\end{align}
Using Lemma \ref{lem:determinant}, we obtain that 
\begin{equation}
\P((\mathcal{B}_1^{1})^c) \leq K \left(1+\frac{c_KM^2}{2\mu\gamma_T}\right)^{K/4}\left(1+\frac{T}{2\gamma_T}\right)^{(d-K)/4} \exp\left(-\frac{n_{\min}T c_0 \Delta_{\min}^2}{144}\right).
\end{equation}
Hence, for any $\delta_1\in(0,1)$, choosing
\begin{equation}
T\geq
\frac{144m}{n_{\min}c_0\Delta_{\min}^2}
\left(
\frac{1}{4}\Psi_T(\gamma_T)
+\log\left(\frac{K}{\delta_1}\right)
\right),
\end{equation}
it yields 
\begin{equation}\label{eq:B1eq4}
\P((\mathcal B_1^{1})^c)\leq\delta_1.
\end{equation}

Finally, since $\P(\mathcal{B}_1) \geq 1- \sum_{i=1}^3\P((\mathcal{B}_1^i)^c)$, from \eqref{eq:B1eq3} and \eqref{eq:B1eq4}, we obtain the desired result.
\end{proof}

\subsection{Control of $\mathcal B_2$.}
Let us recall 
\begin{equation}
\mathcal B_2=
\left\{
\max_{1\leq k\leq K}
\max_{\substack{i,j\in C_k\\i\neq j}}
 \frac{\|(C_T^\gamma)^{-1/2}(\xi_{T,i}-\xi_{T,j})\|_2}{n_k}
\leq {\lambda_T}
\right\}.
\end{equation}
Next proposition provides a non-asymptotic control of the probability of the set.

\begin{proposition}\label{prop:control-B2} Consider Assumptions. Then, if for any $\delta_2 \in (0,1)$
\begin{equation}\label{eq:lambdaControlinB2}
   \lambda_T >  \sqrt{\frac{8m}{Tn_{\min}^2}\Bigl[\log\left(\frac{d(d-1)}{2\delta_2}\right) + \Psi_T(\gamma_T)\Bigr]},
\end{equation}
then  
\begin{equation}
\P(\mathcal B_2) \geq 1 -  \delta_2.
\end{equation}
\end{proposition}

\begin{proof}
By the union bound,
\begin{equation}\label{eq:B2eq1}
\P(\mathcal B_2^c)
\leq \sum_{k=1}^K \sum_{\substack{i,j\in C_k\\i<j}} \P\left( \|(C_T^\gamma)^{-1/2}(\xi_{T,i}-\xi_{T,j})\|_2 >\lambda_T n_k \right).
\end{equation}
For $i,j\in C_k$, with $i\neq j$, let us define
\begin{equation}
M_{T}^{i-j} := \int_0^T X_t\,d(W_{t}^i-W_{t}^j).
\end{equation}
Then,
\begin{equation}
\xi_{T,i}-\xi_{T,j} =\frac{1}{T}M_{T}^{i-j}.
\end{equation}
Since $W_{t}^i$ and $W_{t}^j$ are independent Brownian motions, the quadratic variation matrix of $M_{T}^{i-j}$ is
\begin{equation}
\langle M_{}^{i-j}\rangle_T =2\int_0^T X_tX_t^\top\,dt =2TC_T.
\end{equation}
Following the proof of Proposition \ref{Prop:control-B1}, we apply the concentration inequality established in Theorem 1 of \cite{DeLaPena2009}. Setting $A=M_T^{i-j}$, $C=2TC_T$ and \(V=2T\gamma_T I_d\), we have
\[
A^\top(C+V)^{-1}A
=\frac{1}{2T}(M_T^{i-j})^\top (C_T^\gamma)^{-1}M_T^{i-j}
=\frac{T}{2}\|(C_T^\gamma)^{-1/2}(\xi_{T,i}-\xi_{T,j})\|_2^2.
\]
Hence, Theorem 1 of \cite{DeLaPena2009} yields
\[
\mathbb E\left[
\exp\left(
\frac{T}{8}\|(C_T^\gamma)^{-1/2}(\xi_{T,i}-\xi_{T,j})\|_2^2
\right)\right] \leq
\left(
\mathbb E\left[
\det(I_d+\gamma_T^{-1}C_T)^{1/2}
\right]
\right)^{1/2}
\]
and applying Markov's inequality, for every \(x>0\),
\begin{equation}\label{eq:B2eq2}
\P\left( \|(C_T^\gamma)^{-1/2}(\xi_{T,i}-\xi_{T,j})\|_2>x \right)
\leq \exp\left(-\frac{Tx^2}{8}\right) \E\left[ \det(I_d+\gamma_T^{-1}C_T)^{1/2} \right]^{1/2}.
\end{equation}
From \eqref{eq:B2eq1}, choosing $x=\lambda_T n_k$ and using bound \eqref{eq:B2eq2} gives
\begin{equation}
\begin{aligned}
\P(\mathcal B_2^c)
&\leq \sum_{k=1}^K \frac{n_k(n_k-1)}{2} \max_{\substack{i,j\in C_k\\i<j}} \P\left( \|(C_T^\gamma)^{-1/2}(\xi_{T,i}-\xi_{T,j})\|_2 >\lambda_T n_k \right)\\
&\leq \Bigl(\E\bigl[\det\left(I_d+\gamma_T^{-1}C_T\right)^{1/2}\bigr] \Bigr)^{1/2} \sum_{k=1}^K \frac{n_k(n_k-1)}{2} \exp\left(-\frac{T\lambda_T^2n_k^2}{8}\right)\\
&\leq \frac{d(d-1)}{2}  \Bigl(\E\bigl[\det\left(I_d+\gamma_T^{-1}C_T\right)^{1/2}\bigr] \Bigr)^{1/2}  \exp\left(-\frac{T\lambda_T^2n_{\min}^2}{8}\right).
\end{aligned}
\end{equation}
Finally, using Lemma \ref{lem:determinant}, we conclude that 
\begin{equation}
\P(\mathcal{B}_2^c)\leq \frac{d(d-1)}2\left(1+\frac{c_KM^2}{2\mu\gamma_T}\right)^{K/4}\left(1+\frac{T}{2\gamma_T}\right)^{(d-K)/4}\exp\!\left(-\frac{T\lambda_T^2n_{\min}^2}{8}\right)
\end{equation} 
choosing $\lambda$ such that \eqref{eq:lambdaControlinB2} holds implies the stated result.
\end{proof}

\subsection{Control of $\mathcal{B}_3$}\label{section:B3}

To control the probability of $\mathcal B_3$, we establish a non-asymptotic lower bound on the smallest eigenvalue of $C_T$.
By the orthogonal decomposition \eqref{eq:covariance-decomposition},
\[
\tau_{\min}(C_T)=\tau_{\min}(\widetilde C_T).
\]
The block decomposition makes explicit the different scales in the problem. The block $S_T$ corresponding to the stable Ornstein-Uhlenbeck component remains of constant order as $T$ grows, whereas the Brownian block $Q_T$ grows linearly with $T$ in distribution. Hence, heuristically, the smallest eigenvalue of $C_T$ should eventually be governed by the stable block.
To make this argument rigorous, we rely on the Schur complement of $Q_T$
\begin{equation}\label{eq:schur-complement}
\mathcal S_T:=S_T-R_TQ_T^{-1}R_T^\top.
\end{equation}
The control of $\tau_{\min}(C_T)$ therefore relies on three main ingredients: a lower bound on $\tau_{\min}(S_T)$, a lower bound on $\tau_{\min}(Q_T)$ and an upper bound on the contribution of the mixed block $\|R_TQ_T^{-1}R_T^\top\|_{\op}$.
We establish these three bounds in the following lemmas and then combine them to prove Proposition~\ref{prop:control-B3}.

\subsubsection{Bounds for the stable, Brownian and mixed blocks}
We first consider the Brownian block. Since the projection of the process onto $\operatorname{Im}(H)^\perp$ is a standard $(d-K)$-dimensional Brownian motion, the following result follows directly from Lemma~5.9 in \cite{WNEN2026}.

\begin{lemma}\label{lem:brownian-block}
There exists a universal constant $c_B>0$ such that, for every $x\geq 1$,
\[
\P\left(\tau_{\min}(Q_T)\geq c_B\frac{T}{d-K+x}\right)\geq 1-e^{-x}.
\]
In particular, $Q_T$ is positive definite almost surely.
\end{lemma}

We next derive a lower bound on the smallest eigenvalue of the stable block $S_T$ by controlling its fluctuations around its expectation.
We keep the dependence on $M$, $\mu$ and $L$ explicit to accommodate settings in which the parameters vary with the dimension.
\begin{lemma}\label{lem:stable-block}
Under Assumption~\ref{assump:B}, for every $x>0$,
\[
\P\left(\|S_T-\E[S_T]\|_{\op}>\frac{2M^2}{\mu^{3/2}}\sqrt{\frac{K\log 9+x}{T}}+\frac{4M^2}{\mu^2}\frac{K\log 9+x}{T}\right)\leq 2e^{-x}.
\]
Moreover,
\[
\tau_{\min}(\E[S_T])\geq \frac{1}{2L}-\frac{1-e^{-2LT}}{4L^2T}\geq \frac{1}{2L}-\frac{1}{4L^2T}.
\]
\end{lemma}
\begin{proof}
This proof is an adaptation of the proof of Lemma 5.8 in \cite{WNEN2026} where $B$ is not diagonal and the coordinates of $U$ are no longer independent. Let $\mathcal H_T:=L^2([0,T],dt/T)$. For $u\in\mathbb S^{K-1}$, define
\[
G_u(t):=u^\top U_t,
\]
and let $\mathcal K_{u,T}$ denote the covariance operator of $G_u$ on $\mathcal H_T$. Since $U_0=0$,
\[
U_t=\int_0^t e^{-B(t-s)}\,dW_s^{(1)}.
\]
For $s\leq t$,
\[
\Cov(G_u(s),G_u(t))=u^\top\left(\int_0^s e^{-B(s-v)}e^{-B^\top(t-v)}\,dv\right)u.
\]
Using Assumption~\ref{assump:B},
\begin{equation}\label{eq:covcontrol}
    |\Cov(G_u(s),G_u(t))|\leq M^2\int_0^s e^{-\mu(s-v)}e^{-\mu(t-v)}\,dv\leq\frac{M^2}{2\mu}e^{-\mu|t-s|}.
\end{equation}
Denote the covariance kernel by $k_u(s,t):=\Cov(G_u(s),G_u(t))$. By Schur's test,
\[
\|\mathcal K_{u,T}\|_{\op}\leq\sup_{s\in[0,T]}\frac1T\int_0^T|k_u(s,t)|\,dt\leq\frac{M^2}{\mu^2T}.
\]
Moreover,
\[
\text{tr}(\mathcal K_{u,T})=\frac1T\int_0^T k_u(t,t)\,dt\leq\frac{M^2}{2\mu},
\]
and
\[
\text{tr}(\mathcal K_{u,T}^2)=\frac1{T^2}\int_0^T\int_0^T k_u(s,t)^2\,ds\,dt\leq\frac{M^4}{4\mu^3T}.
\]
Applying the Karhunen--Lo\`eve expansion and the Gaussian quadratic-form inequality (Lemma 1 in \cite{LaurentMassart}) yields, for every $y>0$,
\[
\P\left(\left|u^\top(S_T-\E[S_T])u\right|>2\sqrt{\text{tr}(\mathcal K_{u,T}^2)y}+2\|\mathcal K_{u,T}\|_{\op}y\right)\leq 2e^{-y}.
\]
Using the preceding bounds, we obtain
\[
\P\left(\left|u^\top(S_T-\E[S_T])u\right|>\frac{M^2}{\mu^{3/2}}\sqrt{\frac{y}{T}}+\frac{2M^2}{\mu^2}\frac{y}{T}\right)\leq 2e^{-y}.
\]
Following the same $1/4$-net argument as in the proof of Lemma~5.8 in \cite{WNEN2026}, and taking $y=K\log 9+x$, we obtain
\[
\P\left(\|S_T-\E[S_T]\|_{\op}>\frac{2M^2}{\mu^{3/2}}\sqrt{\frac{K\log 9+x}{T}}+\frac{4M^2}{\mu^2}\frac{K\log 9+x}{T}\right)\leq 2e^{-x}.
\]

It remains to control the smallest eigenvalue of $\E[S_T]$. Unlike Lemma~5.8 in \cite{WNEN2026}, the matrix $\E[S_T]$, given by 
\[
\E[S_T]=\frac1T\int_0^T\int_0^t e^{-Bs}e^{-B^\top s}\,ds\,dt,
\]
is no longer diagonal. However, from Assumption \ref{assump:B}, for every $u\in\mathbb S^{K-1}$,
\[
u^\top e^{-Bs}e^{-B^\top s}u=\|e^{-B^\top s}u\|_2^2.
\]
Moreover, since $\|B\|_{\op}\leq L$,
\[
\|e^{B^\top s}\|_{\op}\leq e^{Ls},
\]
and therefore
\[
\|e^{-B^\top s}u\|_2\geq\sigma_{\min}(e^{-B^\top s})=\|e^{B^\top s}\|_{\op}^{-1}\geq e^{-Ls}.
\]
Consequently,
\[
\tau_{\min}(\E[S_T])\geq\frac1T\int_0^T\int_0^t e^{-2Ls}\,ds\,dt=\frac1{2L}-\frac{1-e^{-2LT}}{4L^2T}\geq\frac1{2L}-\frac1{4L^2T}.
\]
which proves the desired result.
\end{proof}

Finally, we control the contribution of the mixed block to the Schur complement.
\begin{lemma}\label{lem:mixed-block}
Under Assumption~\ref{assump:B}, for every $x>0$,
\[
\P\left(\|R_TQ_T^{-1}R_T^\top\|_{\op}>\frac{8M^2}{\mu^2T}\bigl(d\log 9+x\bigr)\right)\leq 2e^{-x}.
\]
\end{lemma}

\begin{proof}
The proof follows the argument of Lemma~5.10 in \cite{WNEN2026}, with one important modification. In the original setting, the coordinates of the stable component are independent, which allows the argument to be carried out coordinate-wise. This is no longer true here, since $B$ is not diagonal. We therefore work directly along arbitrary directions $u\in\mathbb S^{K-1}$.

Let $\mathcal G_V:=\sigma\{V_t:0\leq t\leq T\}$. Since $Q_T$ is positive definite almost surely by Lemma~\ref{lem:brownian-block}, define on this event
\[
\Gamma_T:=R_TQ_T^{-1/2}.
\]
Then
\[
R_TQ_T^{-1}R_T^\top=\Gamma_T\Gamma_T^\top,
\]
and consequently
\[
\|R_TQ_T^{-1}R_T^\top\|_{\op}=\|\Gamma_T\|_{\op}^2.
\]
For $u\in\mathbb S^{K-1}$ and $v\in\mathbb S^{d-K-1}$, we have
\[
u^\top\Gamma_Tv=\frac1T\int_0^T (u^\top U_t)(v^\top Q_T^{-1/2}V_t)\,dt.
\]
Writing $G_u(t):=u^\top U_t$ and
\[
f_{v,V}(t):=v^\top Q_T^{-1/2}V_t,
\]
this becomes
\[
u^\top\Gamma_Tv=\langle G_u,f_{v,V}\rangle_{\mathcal H_T},
\]
where $\mathcal H_T=L^2([0,T],dt/T)$. Moreover,
\[
\|f_{v,V}\|_{\mathcal H_T}^2=v^\top Q_T^{-1/2}Q_TQ_T^{-1/2}v=1.
\]
Since $U$ and $V$ are independent, conditionally on $\mathcal G_V$, the function $f_{v,V}$ is deterministic, while $G_u$ has the same centered Gaussian law as unconditionally. Let $\mathcal K_{u,T}$ denote the covariance operator of $G_u$. Using the covariance estimate \eqref{eq:covcontrol} and the same Schur-test argument as in the proof of Lemma \ref{lem:stable-block}, we obtain
\[
\|\mathcal K_{u,T}\|_{\op}\leq\frac{M^2}{\mu^2T}.
\]
Therefore, conditionally on $V$,
\[
\Var(u^\top\Gamma_Tv\mid \mathcal G_V)=\langle\mathcal K_{u,T}f_{v,V},f_{v,V}\rangle_{\mathcal H_T}\leq\frac{M^2}{\mu^2T}.
\]
Hence, for every $t>0$,
\[
\P\left(|u^\top\Gamma_Tv|>t\mid \mathcal G_V\right)\leq2\exp\left(-\frac{\mu^2Tt^2}{2M^2}\right).
\]
Let $\mathcal N_K$ and $\mathcal N_{d-K}$ be $1/4$-nets of $\mathbb S^{K-1}$ and $\mathbb S^{d-K-1}$, respectively, with
\[
|\mathcal N_K|\leq9^K,\qquad |\mathcal N_{d-K}|\leq9^{d-K}.
\]
Using
\[
\|\Gamma_T\|_{\op}\leq2\max_{u\in\mathcal N_K,\;v\in\mathcal N_{d-K}}|u^\top\Gamma_Tv|
\]
and a union bound, we obtain
\[
\P\left(\|\Gamma_T\|_{\op}^2>\frac{8M^2}{\mu^2T}(d\log9+x)\right)\leq2e^{-x}.
\]
Finally, since
\[
\|R_TQ_T^{-1}R_T^\top\|_{\op}=\|\Gamma_T\|_{\op}^2,
\]
the desired result follows.
\end{proof}

\subsubsection{Lower bound on the smallest eigenvalue of $C_T$}

\begin{proposition}\label{prop:control-B3}
Suppose that Assumption~\ref{assump:B} holds and let $c_0=1/(4L)$. For $\delta_3\in(0,1)$, set $x_\delta=\log(5/\delta_3)$.
There exists a universal constant $C>0$ such that, if
\begin{equation}\label{eq:Tstar}
T\geq T^\star:=C\max\left\{\frac{M^4L^2}{\mu^3}(K+x_\delta),\frac{M^2L}{\mu^2}(d+x_\delta)\right\},
\end{equation}
then
\[
\P(\mathcal B_3)\geq1-\delta_3.
\]
\end{proposition}

\begin{proof}
By Lemma~\ref{lem:brownian-block}, $Q_T$ is positive definite almost surely. Using the Schur complement defined in \eqref{eq:schur-complement}, the block matrix $\widetilde C_T$ defined in \eqref{eq:covariance-decomposition} admits the factorization
\[
\widetilde C_T
=
\begin{pmatrix}
I&R_TQ_T^{-1}\\
0&I
\end{pmatrix}
\begin{pmatrix}
\mathcal S_T&0\\
0&Q_T
\end{pmatrix}
\begin{pmatrix}
I&0\\
Q_T^{-1}R_T^\top&I
\end{pmatrix}.
\]
Then, the minimum eigenvalue of $\widetilde C_T$ can be bounded from below by
\begin{equation}\label{eq:B3eq1}
\tau_{\min}(\widetilde C_T)
\geq
\frac{
\tau_{\min}(\mathcal S_T)\wedge
\tau_{\min}(Q_T)
}{
(1+\|R_TQ_T^{-1}\|_{\mathrm{op}})^2
}.
\end{equation}
On the other hand, by the definition of the Schur complement,
\begin{equation}\label{eq:B3eq2}
\tau_{\min}(\mathcal S_T)
\geq
\tau_{\min}(S_T)
-\|R_TQ_T^{-1}R_T^\top\|_{\mathrm{op}}.
\end{equation}
Combining  \eqref{eq:B3eq1} and \eqref{eq:B3eq2} yields
\begin{equation}\label{eq:B3eq3}
\tau_{\min}(C_T)
\geq
\frac{
\big[
\tau_{\min}(S_T)
-\|R_TQ_T^{-1}R_T^\top\|_{\mathrm{op}}
\big]
\wedge\tau_{\min}(Q_T)
}{
\big(1+\|R_TQ_T^{-1}\|_{\mathrm{op}}\big)^2
}.
\end{equation}
Let
\[
b:=\frac{1}{2L},\qquad \kappa:=b-c_0=\frac{1}{4L},\qquad c_1:=b-\frac{\kappa}{2}=\frac{3}{8L},
\]
and set $x=x_\delta=\log(5/\delta_3)$. By Lemmas~\ref{lem:brownian-block}, \ref{lem:stable-block} and \ref{lem:mixed-block}, the following inequalities hold simultaneously with probability at least $1-5e^{-x}=1-\delta_3$:
\begin{align}
\tau_{\min}(S_T)&\geq b-\frac{1}{4L^2T}-\frac{2M^2}{\mu^{3/2}}\sqrt{\frac{K\log 9+x}{T}}-\frac{4M^2}{\mu^2}\frac{K\log 9+x}{T},\\
\tau_{\min}(Q_T)&\geq c_B\frac{T}{d-K+x},\\
\|R_TQ_T^{-1}R_T^\top\|_{\op}&\leq\frac{8M^2}{\mu^2T}(d\log 9+x).
\end{align}
Note that $\mu\leq L$, since $e^{-Lt}\leq\|e^{-Bt}\|_{\op}\leq Me^{-\mu t}$ for every $t\geq0$.
Since $M\geq1$ and $K\leq d$, the following inequalities hold for every $T\geq T^\star$ provided that the constant $C$ in~\eqref{eq:Tstar} is sufficiently large
\begin{align}
    \frac{1}{4L^2T}&\leq\frac{\kappa}{6},\\
    \frac{2M^2}{\mu^{3/2}}\sqrt{\frac{K\log 9+x}{T}}+&\frac{4M^2}{\mu^2}\frac{K\log 9+x}{T}\leq\frac{\kappa}{6},\\
    \tau_{\min}(Q_T)&\geq c_1,\label{eq:B3eq4}\\
    \|R_TQ_T^{-1}R_T^\top\|_{\op}
\leq \min &\left\{ \frac{\kappa}{6}, c_1\left(\sqrt{\frac{c_1}{c_0}}-1\right)^2 \right\}.
\end{align}
Consequently,
\[
\begin{aligned}\label{eq:B3eq5}
\tau_{\min}(\mathcal S_T) = \tau_{\min}(S_T-R_TQ_T^{-1}R_T^\top)
\geq
\tau_{\min}(S_T)
-\|R_TQ_T^{-1}R_T^\top\|_{\op}
\geq b-\frac{\kappa}{2}=c_1.
\end{aligned}
\]
Furthermore,
\[
\begin{aligned}\label{eq:B3eq6}
\|R_TQ_T^{-1}\|_{\op}^2
\leq
\frac{\|R_TQ_T^{-1}R_T^\top\|_{\op}}
{\tau_{\min}(Q_T)}\leq
\left(\sqrt{\frac{c_1}{c_0}}-1\right)^2.
\end{aligned}
\]
Combining \eqref{eq:B3eq3}, \eqref{eq:B3eq4}, \eqref{eq:B3eq5} and \eqref{eq:B3eq6} we obtain
\begin{equation}
\tau_{\min}(C_T)
\geq
\frac{
\tau_{\min}(S_T-R_TQ_T^{-1}R_T^\top)
\wedge\tau_{\min}(Q_T)
}{
(1+\|R_TQ_T^{-1}\|_{\op})^2
}
\geq
\frac{c_1}{\left(\sqrt{c_1/c_0}\right)^2}
=c_0.
\end{equation}
which proofs the desired result.
\end{proof}

\subsection{Proof of Corollaries~\ref{cor:high-dimension} and \ref{cor:mean-field}}
\label{proof:high-dimension}

We verify the conditions of
Theorem~\ref{theorem:NonasymptoticGuarantees} in each of the
three regimes, i.e. \textit{balanced}, \textit{unbalanced} and \textit{mean-field}.

Since $\Theta_d$ is symmetric positive definite and
$B=N^{1/2}\Theta_d N^{1/2}$, we have
\[
    n_{\min}\tau_{\min}(\Theta_d)
    \leq \tau_{\min}(B)
    \leq \tau_{\max}(B)
    \leq n_{\max}\tau_{\max}(\Theta_d).
\]
Hence, Assumption~\ref{assump:B} holds with
\[
    M=1,\qquad
    \mu=n_{\min}\tau_{\min}(\Theta_d),\qquad
    L=n_{\max}\tau_{\max}(\Theta_d).
\]

The orders of the minimum separation follow from
\eqref{eq:cluster-separation-scaling}.
Since $\Theta_0$ is fixed and invertible, its rows are
pairwise distinct. Hence, in the \textit{balanced} regime (i),
\[
    \Delta_{\min}^2
    =\min_{k\neq\ell}\sum_{j=1}^K
    n_j(\Theta_{0,kj}-\Theta_{0,\ell j})^2
    \asymp d.
\]
In the \textit{mean field} regime, which we label (iii), the normalization of the interaction
coefficients by $d$ together with the above immediately yields
$\Delta_{\min}^2\asymp d^{-1}$.

In the \textit{unbalanced} regime (ii), for any $k\neq\ell$,
\[
    \|\alpha_k^0-\alpha_\ell^0\|_2^2
    =n_1(\Theta_{k1}-\Theta_{\ell 1})^2
    +\sum_{j=2}^K n_j
    (\Theta_{kj}-\Theta_{\ell j})^2.
\]
We distinguish two cases.

\begin{itemize}
    \item[(iia)] If any two clusters differ in their interaction with at least one of the larger clusters, the second term is of order $d$. Hence $\Delta_{\min}\asymp\sqrt d$, and a sufficient condition for cluster consistency is
    \[
    T\gg d^{3-2\beta}\log d.
    \]

    \item[(iib)] If there exist two clusters that differ only in their interaction with the smallest cluster, we have $\Delta_{\min}\asymp d^{\beta/2}$, and a sufficient condition for cluster consistency is
    \[
    T\gg d^{4-3\beta}\log d.
    \]
\end{itemize}
Overall, recalling that
$\|\alpha_k^0\|_2^2=\sum_{j=1}^K n_j\Theta_{kj}^2$,
we obtain the following orders, up to multiplicative constants
independent of $d$.
\[
\begin{array}{c|ccccc}
\text{Regime}
& n_{\min} & \mu & L & A_{\max} & \Delta_{\min}\\
\hline
\mathrm{(i)}
& d & d & d & \sqrt d & \sqrt d\\
\mathrm{(ii\text{-}a)}
& d^\beta & d^\beta & d & \sqrt d & \sqrt d\\
\mathrm{(ii\text{-}b)}
& d^\beta & d^\beta & d & \sqrt d & d^{\beta/2} \\
\mathrm{(iii)}
& d & 1 & 1 & d^{-1/2} & d^{-1/2}\\
\end{array}
\]

Since $K$ is fixed, $M=1$ and $c_0=1/(4L)$, the time
requirement in Proposition~\ref{prop:control-B3}, applied
with $\delta_3=\delta/3$, satisfies
\[
    T^\star\asymp
    \frac{L^2}{\mu^3}\log d+\frac{L}{\mu^2}d.
\]
Moreover, since $\gamma_T=T^{-1}$,
condition~\eqref{eq:ConditionGamma_T} becomes
\[
    T>\frac{24LA_{\max}}{\Delta_{\min}}.
\]
Both conditions are satisfied for all sufficiently large $d$
under the respective assumptions on $T$.

It remains to verify condition~\eqref{eq:ConditionRho_T}.
Since $\mu$ is bounded away from zero in all three regimes,
we have $\Psi_T(T^{-1})\asymp\log T$.
Using $m\asymp d$ and $d-n_{\min}\asymp d$, we obtain
\[
    \rho_T^2\asymp
    \frac{d^3L}{Tn_{\min}^2\Delta_{\min}^2}
    (\log T+\log d).
\]
Substituting the orders given above yields
\[
    \rho_T^2\asymp
    \frac{\log T+\log d}{T}
    \begin{cases}
        d, & \mathrm{(i)},\\
        d^{3-2\beta}, & \mathrm{(ii\text{-}a)},\\
        d^{4-3\beta}, & \mathrm{(ii\text{-}b)}, \\
        d^2, & \mathrm{(iii)},\\
    \end{cases}
\]
Consequently, $\rho_T\to0$ under the respective conditions
on $T$. In particular, for all sufficiently large $d$,
\[
    \lambda_2<\sqrt{\lambda_1\lambda_2}<\lambda_1.
\]
An application of Theorem~\ref{theorem:NonasymptoticGuarantees}
therefore gives
\[
    \P(\widehat{\mathcal C}=\mathcal C^0)
    \geq 1-d^{-r}\longrightarrow1,
\]
which concludes the proof.

\subsection{Proof of Theorem \ref{theo:estim_int_matrix}}\label{proof:post-estimation}

\begin{proof}
Recall that, under the conditions of the exact recovery theorem,
\[
\P(\mathcal B_1\cap\mathcal B_2\cap\mathcal B_3)\geq1-\delta.
\]
On this event, the estimated partition coincides with the true partition. After relabeling the estimated clusters if necessary, the post-clustering estimator can therefore be written as
\[
\widehat B^{\mathrm{post}}=-\left(\frac1T\int_0^T dU_t\,U_t^\top\right)S_T^{-1},
\]
where $S_T$ is the empirical covariance matrix of the stable block introduced in \eqref{eq:blocks}.
Using that $dU_t=-BU_t\,dt+dW_t^{(1)}$, we have
\[
\widehat B^{\mathrm{post}}-B=-\left(\frac1T\int_0^T dW_t^{(1)}\,U_t^\top\right)S_T^{-1}.
\]
Taking the Frobenius norm and using the operator norm inequality, we obtain
\[
\|\widehat B^{\mathrm{post}}-B\|_F\leq\left\|\frac1T\int_0^T dW_t^{(1)}\,U_t^\top\right\|_F\|S_T^{-1}\|_{\op}.
\]
Since $S_T=H^\top C_TH$ and $H^\top H=I_K$, we have
\[
\tau_{\min}(S_T)=\inf_{\|u\|_2=1}(Hu)^\top C_T(Hu)\geq\tau_{\min}(C_T).
\]
Therefore, on $\mathcal B_3$, the matrix $S_T$ is invertible and $\|S_T^{-1}\|_{\op}\leq\frac1{c_0} = 4L$.
Hence on $\mathcal B_1\cap\mathcal B_2\cap\mathcal B_3$
\[
\|\widehat B^{\mathrm{post}}-B\|_F\leq\frac1{c_0}\left\|\frac1T\int_0^T dW_t^{(1)}\,U_t^\top\right\|_F.
\]
By It\^o's isometry,
\[
\E\left[\left\|\frac1T\int_0^T dW_t^{(1)}\,U_t^\top\right\|_F^2\right]=\frac1{T^2}\sum_{k,\ell=1}^K\E\left[\left(\int_0^T U_t^\ell\,dW_t^{(1),k}\right)^2\right].
\]
Hence,
\[
\E\left[\left\|\frac1T\int_0^T dW_t^{(1)}\,U_t^\top\right\|_F^2\right]=\frac1{T^2}\sum_{k,\ell=1}^K\int_0^T\E[(U_t^\ell)^2]\,dt=\frac K{T^2}\int_0^T\E[\|U_t\|_2^2]\,dt.
\]
Recall that, since $U_0=0$,
\[
U_t=\int_0^t e^{-B(t-s)}\,dW_s^{(1)}.
\]
Using again It\^o's isometry and Assumption~\ref{assump:B}, we obtain
\[
\E[\|U_t\|_2^2]=\int_0^t\|e^{-B(t-s)}\|_F^2\,ds\leq K\int_0^t\|e^{-B(t-s)}\|_{\op}^2\,ds\leq KM^2\int_0^t e^{-2\mu(t-s)}\,ds\leq\frac{KM^2}{2\mu}.
\]
Combining the preceding inequalities, we obtain
\[
\E\left[\left\|\frac1T\int_0^T dW_t^{(1)}\,U_t^\top\right\|_F^2\right]\leq\frac{M^2K^2}{2\mu T}.
\]
By Markov's inequality, for every $\eta\in(0,1)$,
\[
\P\left(\left\|\frac1T\int_0^T dW_t^{(1)}\,U_t^\top\right\|_F>\frac{MK}{\sqrt{2\mu\eta T}}\right)\leq\eta.
\]
Combining this bound with $\P(\mathcal B_1\cap\mathcal B_2\cap\mathcal B_3)\geq1-\delta$, we obtain with probability at least $1-\delta-\eta$ that $\widehat{\mathcal C}=\mathcal C^0$ and
\[
\|\widehat B^{\mathrm{post}}-B\|_F\leq\frac{4MLK}{\sqrt{2\mu\eta T}}.
\]

Finally, on the event of exact cluster-recovery
\[
N^{1/2}(\widehat\Theta^{\mathrm{post}}-\Theta)N^{1/2}=\widehat B^{\mathrm{post}}-B,
\]
which gives the first bound. Moreover,
\[
\|\widehat\Theta^{\mathrm{post}}-\Theta\|_F\leq\|N^{-1/2}\|_{\op}^2\|\widehat B^{\mathrm{post}}-B\|_F.
\]
Since $\|N^{-1/2}\|_{\op}^2=1/n_{\min}$, we conclude that
\[
\|\widehat\Theta^{\mathrm{post}}-\Theta\|_F\leq\frac{4MLK}{n_{\min}\sqrt{2\mu\eta T}}.
\]
\end{proof}

\subsection{Proof of Proposition \ref{prop:agglomeration}.}\label{proof:agglomeration}

\begin{proof}
    We start by rewriting our loss function in terms of the ridge estimator. 
    Recall that $C_T^\gamma=C_T+\gamma_T I_d$. The ridge estimator is defined as the solution to the 
    $\ell_2$-penalised problem, with closed form solution,
    \[
    \widehat A^{\mathrm{ridge}} =
    \arg \min_A
    \mathcal L_T(A)
    +\frac{\gamma_T}{2}\|A\|_F^2
    =
    -\left(\frac1T\int_0^T dX_t X_t^\top\right){(C_T^\gamma)}^{-1}.
    \]
    To complete the square, we first write the quadratic part of the
    objective function as
    \begin{align}
        \mathcal{L} _T(A)+\frac{\gamma_T}{2}\|A\|_F^2
        &=
        \mathrm{tr}\left(
        A^\top\frac1T\int_0^T dX_t X_t^\top
        \right)
        +\frac12\mathrm{tr}(AC_T^\gamma A^\top).
    \end{align}
By the definition of the ridge estimator, we have
    \[
        \frac1T\int_0^T dX_t X_t^\top
        =-\widehat A^{\mathrm{ridge}}C_T^\gamma.
    \]
    Substituting this expression and using the properties of the trace,
    we obtain
    \begin{align}
        \mathcal L_T(A)+\frac{\gamma_T}{2}\|A\|_F^2
        &=
        -\mathrm{tr}(A^\top\widehat A^{\mathrm{ridge}}C_T^\gamma)
        +\frac12\mathrm{tr}(AC_T^\gamma A^\top)\\
        &=
        \frac12\mathrm{tr}(AC_T^\gamma A^\top)
        -\mathrm{tr}\left(
        AC_T^\gamma(\widehat A^{\mathrm{ridge}})^\top
        \right).
    \end{align}
    Now, expanding the following quadratic expression gives
    \begin{align}
        &\frac12\mathrm{tr}\left(
        (A-\widehat A^{\mathrm{ridge}})
        C_T^\gamma
        (A-\widehat A^{\mathrm{ridge}})^\top
        \right)\\
        &\qquad=
        \frac12\mathrm{tr}(AC_T^\gamma A^\top)
        -\mathrm{tr}\left(
        AC_T^\gamma(\widehat A^{\mathrm{ridge}})^\top
        \right)\\
        &\qquad\quad+
        \frac12\mathrm{tr}\left(
        \widehat A^{\mathrm{ridge}}C_T^\gamma
        (\widehat A^{\mathrm{ridge}})^\top
        \right),
    \end{align}
    where the last term is independent of $A$.
    We can therefore rewrite the objective function, up to an additive
constant independent of $A$, as
\begin{equation}
\begin{aligned}
    Q_T(A)
    ={}&
    \frac12
    \|(A-\widehat A^{\mathrm{ridge}})
    (C_T^\gamma)^{1/2}\|_F^2\\
    &+
    \lambda_T\sum_{i<j}
    \|(C_T^\gamma)^{1/2}(A_{i\cdot}-A_{j\cdot})
    \|_2.
\end{aligned}
\end{equation}

Introducing the change of variables $F=A(C_T^\gamma)^{1/2}$,
the minimization problem becomes
\begin{equation}\label{eq:objective-quadratic}
    \min_{F\in\mathbb R^{d\times d}}
    \left\{
    \frac12\|F-\widehat A^{\mathrm{ridge}}
    (C_T^\gamma)^{1/2}\|_F^2
    +
    \lambda_T\sum_{i<j}
    \|F_{i\cdot}-F_{j\cdot}\|_2
    \right\}.
\end{equation}
This is precisely the classical convex clustering problem with
uniform weights. Therefore we can apply \cite[Corollary 2]{jiang2020recovery}, and the corresponding
regularization path is agglomerative for parameters $F$. But then, the property also holds for the original parameters $A$, since 
\[
    F_{i\cdot}=F_{j\cdot}
    \quad\Longleftrightarrow\quad
    (C_T^\gamma)^\frac 12A_{i\cdot} = (C_T^\gamma)^\frac 12A_{j\cdot}
    \quad\Longleftrightarrow\quad
    A_{i\cdot}=A_{j\cdot}.
\]
\end{proof}

\subsection{Proof of Proposition \ref{prop:ic-consistency}.}\label{proof:BIC}

We begin with the following auxiliary result.

\begin{lemma}\label{lem:control-GT}
Under Assumption~\ref{assump:B}, for fixed $d$, we have
\[
    G_T:=\sum_{i=1}^d
    \xi_{T,i}^\top C_T^{-1}\xi_{T,i}
    =O_{\mathbb P}\left(\frac{\log T}{T}\right).
\]
\end{lemma}

\begin{proof}
Following the proof of Proposition~\ref{Prop:control-B1},
we apply \eqref{eq:B1eq1} with $A=T\xi_{T,i}$,
$C=TC_T$ and $V=I_d$. This yields
\[
    \mathbb E\left[
    \exp\left(
        \frac{T}{4}\xi_{T,i}^\top
        (C_T+T^{-1}I_d)^{-1}\xi_{T,i}
    \right)\right]
    \leq
    \left(
        \mathbb E\left[
        \det(I_d+TC_T)^{1/2}
        \right]
    \right)^{1/2}.
\]
Hence, by Markov's inequality and a union bound,
for every $x>0$,
\begin{align}
    &\mathbb P\left(
        \max_{1\leq i\leq d}
        \xi_{T,i}^\top(C_T+T^{-1}I_d)^{-1}\xi_{T,i}
        >x
    \right)\\
    &\qquad\leq
    d\exp\left(-\frac{Tx}{4}\right)
    \left(
        \mathbb E\left[
        \det(I_d+TC_T)^{1/2}
        \right]
    \right)^{1/2}.
\end{align}
By Lemma~\ref{lem:determinant}, we have
\begin{align}
    \left(
        \mathbb E\left[
        \det(I_d+TC_T)^{1/2}
        \right]
    \right)^{1/2}
    &\leq
    \left(1+\frac{c_KM^2T}{2\mu}\right)^{K/4}
    \left(1+\frac{T^2}{2}\right)^{(d-K)/4}\\
    &=O\left(T^{(2d-K)/4}\right).
\end{align}
Taking $x=b\log(T)/T$ for some $b>2d-K$, we obtain
\[
    \max_{1\leq i\leq d}
    \xi_{T,i}^\top(C_T+T^{-1}I_d)^{-1}\xi_{T,i}
    =O_{\mathbb P}\left(\frac{\log T}{T}\right).
\]

Finally, observe that on $\mathcal B_3$,
\[
    C_T+T^{-1}I_d
    \preceq
    \left(1+\frac{1}{Tc_0}\right)C_T,
\]
and therefore
\[
    C_T^{-1}
    \preceq
    \left(1+\frac{1}{Tc_0}\right)
    (C_T+T^{-1}I_d)^{-1}.
\]
Consequently, on $\mathcal B_3$,
\[
    G_T\leq
    d\left(1+\frac{1}{Tc_0}\right)
    \max_{1\leq i\leq d}
    \xi_{T,i}^\top(C_T+T^{-1}I_d)^{-1}\xi_{T,i}.
\]
Since $\mathbb P(\mathcal B_3)\to1$ by
Proposition~\ref{prop:control-B3}, the conclusion follows.
\end{proof}

\begin{proof}[Proof of Proposition \ref{prop:ic-consistency}]
On $\mathcal E_T$, let $\lambda_0\in\Lambda_{0,T}$.
Since $\widehat{\mathcal C}_{\lambda_0}=\mathcal C^0$,
the true interaction matrix $A^0$ belongs to the model
associated with $\widehat{\mathcal C}_{\lambda_0}$.
Hence, by the definition of the post-clustering estimator,
\[
    \mathcal L_T(\widehat A^{\mathrm{post}}_{\lambda_0})
    \leq \mathcal L_T(A^0).
\]
Consequently, for every $\lambda\in\Lambda_T$,
\begin{align}
    \mathrm{IC}_T(\lambda)-\mathrm{IC}_T(\lambda_0)
    &\geq
    2\left(
        \mathcal L_T(\widehat A^{\mathrm{post}}_\lambda)
        -\mathcal L_T(A^0)
    \right)
    +\nu_T(\widehat K_\lambda^2-K^2).
    \label{eq:IC-comparison}
\end{align}

We first establish a lower bound for the likelihood
difference. Recalling the definition of $\xi_{T,i}$
in \eqref{martingaleTerm}, for every
$A\in\mathbb R^{d\times d}$, we have
\begin{align}
    2\left(\mathcal L_T(A)-\mathcal L_T(A^0)\right)
    &=
    \frac1T\int_0^T
    \|(A-A^0)X_t\|_2^2\,dt
    +\frac2T\int_0^T
    ((A-A^0)X_t)^\top dW_t\\
    &=
    \|(A-A^0)C_T^{1/2}\|_F^2
    +2\sum_{i=1}^d
    (A_{i\cdot}-A^0_{i\cdot})\xi_{T,i}.
\end{align}
By the Cauchy--Schwarz inequality,
\begin{align}
    &\left|
    \sum_{i=1}^d
    (A_{i\cdot}-A^0_{i\cdot})^\top\xi_{T,i}
    \right|\\
    &\qquad=
    \left|
    \sum_{i=1}^d
    (A_{i\cdot}-A^0_{i\cdot})^\top
    C_T^{1/2}C_T^{-1/2}\xi_{T,i}
    \right|\\
    &\qquad\leq
    \|(A-A^0)C_T^{1/2}\|_F
    \left(
        \sum_{i=1}^d
        \xi_{T,i}^\top C_T^{-1}\xi_{T,i}
    \right)^{1/2}\\
    &\qquad=
    \|(A-A^0)C_T^{1/2}\|_F\sqrt{G_T}.
\end{align}
Using Young's inequality, we obtain
\begin{equation}\label{eq:IC-likelihood-bound}
    2\left(\mathcal L_T(A)-\mathcal L_T(A^0)\right)
    \geq
    \frac12\|(A-A^0)C_T^{1/2}\|_F^2
    -2G_T.
\end{equation}
Moreover, by Lemma~\ref{lem:control-GT} and the assumptions
on $\nu_T$,
\begin{equation}\label{eq:IC-noise-bound}
    G_T
    =O_{\mathbb P}\left(\frac{\log T}{T}\right)
    =o_{\mathbb P}(\nu_T).
\end{equation}
We now distinguish between under-fitted and over-fitted
models.

\paragraph{Underfitting.}
Let $\lambda\in\Lambda_{-,T}$.
On $\mathcal E_T$, by Proposition~\ref{prop:agglomeration},
the estimated partition is a strict coarsening of
$\mathcal C^0$. Hence, there exist two distinct true
clusters $C_k$ and $C_\ell$ belonging to the same
estimated cluster.

Denoting by $a$ the common row of
$\widehat A^{\mathrm{post}}_\lambda$ associated with
these two clusters, we have
\begin{align}
    \|\widehat A^{\mathrm{post}}_\lambda-A^0\|_F^2
    &\geq
    n_k\|a-\alpha_k^0\|_2^2
    +n_\ell\|a-\alpha_\ell^0\|_2^2\\
    &\geq
    \inf_{u\in\mathbb R^d}
    \left\{
        n_k\|u-\alpha_k^0\|_2^2
        +n_\ell\|u-\alpha_\ell^0\|_2^2
    \right\}\\
    &=
    \frac{n_kn_\ell}{n_k+n_\ell}
    \|\alpha_k^0-\alpha_\ell^0\|_2^2\\
    &\geq
    \frac{n_{\min}\Delta_{\min}^2}{2}.
\end{align}
It follows that, on $\mathcal E_T\cap\mathcal B_3$,
\begin{align}
    \|(\widehat A^{\mathrm{post}}_\lambda-A^0)
    C_T^{1/2}\|_F^2
    &\geq
    c_0\|\widehat A^{\mathrm{post}}_\lambda-A^0\|_F^2\\
    &\geq
\frac{c_0n_{\min}\Delta_{\min}^2}{2}.
\end{align}
Combining \eqref{eq:IC-comparison} and
\eqref{eq:IC-likelihood-bound}, we obtain
\begin{equation}\label{eq:IC-underfitting}
    \inf_{\lambda\in\Lambda_{-,T}}
    \left(
        \mathrm{IC}_T(\lambda)-\mathrm{IC}_T(\lambda_0)
    \right)
    \geq
    \frac{c_0n_{\min}\Delta_{\min}^2}{4}
    -2G_T-\nu_T K^2.
\end{equation}
Since $G_T=o_{\mathbb P}(1)$ and $\nu_T\to0$,
the right-hand side converges in probability to a
strictly positive constant.

\paragraph{Overfitting.}
Let $\lambda\in\Lambda_{+,T}$.
Since $\widehat K_\lambda\geq K+1$, we have
\[
    \widehat K_\lambda^2-K^2\geq 2K+1.
\]
Thus, dropping the non-negative quadratic term in
\eqref{eq:IC-likelihood-bound} and using
\eqref{eq:IC-comparison}, we obtain on $\mathcal E_T$
\begin{equation}\label{eq:IC-overfitting}
    \inf_{\lambda\in\Lambda_{+,T}}
    \left(
        \mathrm{IC}_T(\lambda)-\mathrm{IC}_T(\lambda_0)
    \right)
    \geq
    (2K+1)\nu_T-2G_T.
\end{equation}
By \eqref{eq:IC-noise-bound}, the right-hand side is
strictly positive with probability tending to one.

\paragraph{Conclusion.}
Combining \eqref{eq:IC-underfitting} and
\eqref{eq:IC-overfitting}, we obtain
\begin{align}
    &\mathbb P\left(
        \{\widehat{\mathcal C}_{\widehat\lambda}
        \neq\mathcal C^0\}\cap\mathcal E_T
    \right)\\
    &\quad\leq
    \mathbb P(\mathcal B_3^c)
    +\mathbb P\left(
        2G_T+\nu_T K^2
        \geq\frac{c_0n_{\min}\Delta_{\min}^2}{4}
    \right)
    +\mathbb P\left(
        2G_T\geq(2K+1)\nu_T
    \right).
\end{align}
All three terms converge to zero by
Proposition~\ref{prop:control-B3},
\eqref{eq:IC-noise-bound} and the assumptions on $\nu_T$.
Finally, since
$\liminf_{T\to\infty}\mathbb P(\mathcal E_T)>0$,
we conclude that
\[
    \mathbb P\left(
        \widehat{\mathcal C}_{\widehat\lambda}
        \neq\mathcal C^0
        \,\middle|\,\mathcal E_T
    \right)
    \longrightarrow 0.
\]
\end{proof}

\bibliography{biblio2}

\appendix
\section{Additional numerical results}
\label{app:ou-balanced}
\begin{table}[!ht]
\centering
\caption{Results over 100 trajectories for each dimension. Exact recovery and mean ARI
are common to BIC and BIC\(^{+}\). The two columns under mean \(\widehat K\)
report the average number of selected classes. The four rightmost columns report
per-entry drift MSE multiplied by \(10^3\). MLE is the unrestricted estimate.
Oracle uses the true partition.}
\label{tab:ou-balanced-all}
\footnotesize\setlength{\tabcolsep}{2.5pt}\renewcommand{\arraystretch}{1.085}
\begin{tabular*}{\linewidth}{@{\extracolsep{\fill}}rrrrrrrrrrr@{}}
\toprule
&&&&&\multicolumn{2}{c}{Mean $\widehat K$} & \multicolumn{4}{c}{$10^3\,\mathrm{MSE}$} \\
\cmidrule(lr){6-7}\cmidrule(l){8-11}
$d$ & $T/d$ & $T$ & Exact (\%) & ARI & BIC & BIC$^{+}$ & BIC & BIC$^{+}$ & MLE & Oracle \\
\midrule
10 & 12.5 & 125 & 0 & 0.337 & 8.24 & 8.24 & 26.724 & 26.724 & 32.345 & 9.345 \\
 & 15 & 150 & 3 & 0.575 & 6.82 & 6.82 & 18.607 & 18.607 & 27.091 & 8.157 \\
 & 17.5 & 175 & 6 & 0.717 & 5.81 & 5.81 & 13.184 & 13.184 & 22.382 & 7.044 \\
 & 18.75 & 187.5 & 17 & 0.771 & 5.30 & 5.30 & 11.575 & 11.575 & 20.710 & 6.639 \\
 & 20 & 200 & 22 & 0.806 & 5.00 & 5.00 & 10.381 & 10.381 & 19.259 & 6.316 \\
 & 21.25 & 212.5 & 30 & 0.830 & 4.76 & 4.76 & 9.247 & 9.247 & 18.094 & 5.915 \\
 & 22.5 & 225 & 45 & 0.864 & 4.41 & 4.41 & 8.253 & 8.253 & 16.988 & 5.449 \\
 & 25 & 250 & 63 & 0.916 & 3.87 & 3.87 & 6.438 & 6.438 & 15.095 & 4.899 \\
 & 31.25 & 312.5 & 91 & 0.982 & 3.19 & 3.19 & 4.455 & 4.455 & 11.969 & 4.101 \\
 & 37.5 & 375 & 98 & 0.996 & 3.04 & 3.04 & 3.802 & 3.802 & 10.029 & 3.677 \\
 & 43.75 & 437.5 & 100 & 1.000 & 3.00 & 3.00 & 3.393 & 3.393 & 8.630 & 3.393 \\
 & 50 & 500 & 100 & 1.000 & 3.00 & 3.00 & 3.052 & 3.052 & 7.489 & 3.052 \\
 & 56.25 & 562.5 & 100 & 1.000 & 3.00 & 3.00 & 2.821 & 2.821 & 6.811 & 2.821 \\
 & 62.5 & 625 & 100 & 1.000 & 3.00 & 3.00 & 2.635 & 2.635 & 6.217 & 2.635 \\
 & 68.75 & 687.5 & 100 & 1.000 & 3.00 & 3.00 & 2.521 & 2.521 & 5.884 & 2.521 \\
 & 75 & 750 & 100 & 1.000 & 3.00 & 3.00 & 2.407 & 2.407 & 5.469 & 2.407 \\
\midrule
30 & 12.5 & 375 & 0 & 0.000 & 30.00 & 1.00 & 11.889 & 877.623 & 11.889 & 2.094 \\
 & 15 & 450 & 0 & 0.000 & 30.00 & 1.00 & 9.752 & 877.622 & 9.752 & 1.984 \\
 & 17.5 & 525 & 0 & 0.008 & 29.82 & 29.82 & 8.267 & 8.267 & 8.310 & 1.859 \\
 & 18.75 & 562.5 & 0 & 0.191 & 25.68 & 25.68 & 6.827 & 6.827 & 7.788 & 1.818 \\
 & 20 & 600 & 17 & 0.574 & 15.78 & 15.78 & 4.409 & 4.409 & 7.329 & 1.792 \\
 & 21.25 & 637.5 & 66 & 0.890 & 6.60 & 6.60 & 2.424 & 2.424 & 6.867 & 1.729 \\
 & 22.5 & 675 & 87 & 0.965 & 4.17 & 4.17 & 1.910 & 1.910 & 6.544 & 1.700 \\
 & 25 & 750 & 100 & 1.000 & 3.00 & 3.00 & 1.650 & 1.650 & 5.983 & 1.650 \\
 & 31.25 & 937.5 & 100 & 1.000 & 3.00 & 3.00 & 1.593 & 1.593 & 4.970 & 1.593 \\
 & 37.5 & 1125 & 100 & 1.000 & 3.00 & 3.00 & 1.535 & 1.535 & 4.258 & 1.535 \\
 & 43.75 & 1312.5 & 100 & 1.000 & 3.00 & 3.00 & 1.470 & 1.470 & 3.806 & 1.470 \\
 & 50 & 1500 & 100 & 1.000 & 3.00 & 3.00 & 1.435 & 1.435 & 3.481 & 1.435 \\
 & 56.25 & 1687.5 & 100 & 1.000 & 3.00 & 3.00 & 1.411 & 1.411 & 3.239 & 1.411 \\
 & 62.5 & 1875 & 100 & 1.000 & 3.00 & 3.00 & 1.397 & 1.397 & 3.032 & 1.397 \\
 & 68.75 & 2062.5 & 100 & 1.000 & 3.00 & 3.00 & 1.388 & 1.388 & 2.865 & 1.388 \\
 & 75 & 2250 & 100 & 1.000 & 3.00 & 3.00 & 1.369 & 1.369 & 2.725 & 1.369 \\
\midrule
100 & 12.5 & 1250 & 0 & 0.000 & 100.00 & 1.00 & 4.558 & 871.337 & 4.558 & 1.356 \\
 & 15 & 1500 & 0 & 0.000 & 100.00 & 1.00 & 3.911 & 871.338 & 3.911 & 1.333 \\
 & 17.5 & 1750 & 0 & 0.000 & 100.00 & 1.00 & 3.473 & 871.336 & 3.473 & 1.323 \\
 & 18.75 & 1875 & 0 & 0.000 & 100.00 & 1.00 & 3.306 & 871.333 & 3.306 & 1.318 \\
 & 20 & 2000 & 0 & 0.183 & 85.49 & 30.05 & 2.847 & 488.991 & 3.163 & 1.317 \\
 & 21.25 & 2125 & 35 & 0.777 & 28.93 & 28.93 & 1.729 & 1.729 & 3.034 & 1.315 \\
 & 22.5 & 2250 & 100 & 1.000 & 3.00 & 3.00 & 1.314 & 1.314 & 2.916 & 1.314 \\
 & 25 & 2500 & 100 & 1.000 & 3.00 & 3.00 & 1.308 & 1.308 & 2.735 & 1.308 \\
 & 31.25 & 3125 & 100 & 1.000 & 3.00 & 3.00 & 1.303 & 1.303 & 2.423 & 1.303 \\
 & 37.5 & 3750 & 100 & 1.000 & 3.00 & 3.00 & 1.289 & 1.289 & 2.202 & 1.289 \\
 & 43.75 & 4375 & 100 & 1.000 & 3.00 & 3.00 & 1.277 & 1.277 & 2.048 & 1.277 \\
 & 50 & 5000 & 100 & 1.000 & 3.00 & 3.00 & 1.274 & 1.274 & 1.943 & 1.274 \\
 & 56.25 & 5625 & 100 & 1.000 & 3.00 & 3.00 & 1.267 & 1.267 & 1.854 & 1.267 \\
 & 62.5 & 6250 & 100 & 1.000 & 3.00 & 3.00 & 1.267 & 1.267 & 1.792 & 1.267 \\
 & 68.75 & 6875 & 100 & 1.000 & 3.00 & 3.00 & 1.264 & 1.264 & 1.740 & 1.264 \\
 & 75 & 7500 & 100 & 1.000 & 3.00 & 3.00 & 1.264 & 1.264 & 1.698 & 1.264 \\
\bottomrule
\end{tabular*}

\end{table}

In tables~\ref{tab:ou-unbalanced} and~\ref{tab:ou-mean-field} Path and BIC count
runs in which the true partition appeared on the grid and was selected, respectively.
ARI denotes the adjusted Rand index. Drift MSE averages
$d^{-2}\lVert\widehat A-A^0\rVert_F^2$ over all runs. Parentheses give Monte Carlo
standard errors. The oracle uses the true groups.

\begin{table}[!htbp]
  \centering
  \caption[Recovery and drift estimation for unbalanced groups]{Exact recovery and drift estimation for unbalanced groups at $d=100$.
  Each design uses ten trajectories and $u=T/d^{3-2\beta}$.}
  \label{tab:ou-unbalanced}
  \small
  \setlength{\tabcolsep}{10.7pt}
  \renewcommand{\arraystretch}{0.94}
  \resizebox{\linewidth}{!}{%
    \begin{tabular}{@{}rrrrrrrrr@{}}
    \toprule
      & & \multicolumn{2}{c}{Exact} & \multicolumn{2}{c}{Mean}
        & \multicolumn{3}{c}{Drift MSE $\times 10^{3}$} \\
    \cmidrule(lr){3-4}\cmidrule(lr){5-6}\cmidrule(l){7-9}
    $T$ & $u$ & Path & BIC & $\widehat K$ & ARI & Unrestricted & BIC refit (SE) & Oracle \\
    \midrule
    \multicolumn{9}{@{}l}{$\beta=1/2$, group sizes $(10,45,45)$} \\
    $10{,}000$ & 1 & 0 & 0 & 12 & 0.981 & 3.296 & 2.989 (0.041) & 2.963 \\
    $18{,}000$ & 1.8 & 0 & 0 & 12 & 0.981 & 3.198 & 3.025 (0.033) & 3.009 \\
    $19{,}000$ & 1.9 & 0 & 0 & 12 & 0.981 & 3.191 & 3.027 (0.031) & 3.012 \\
    $20{,}000$ & 2 & 1 & 1 & 11.1 & 0.983 & 3.181 & 3.023 (0.029) & 3.011 \\
    $20{,}500$ & 2.05 & 2 & 2 & 10.2 & 0.985 & 3.171 & 3.018 (0.029) & 3.008 \\
    $21{,}000$ & 2.1 & 7 & 7 & 5.7 & 0.994 & 3.167 & 3.012 (0.029) & 3.008 \\
    $21{,}500$ & 2.15 & 8 & 8 & 4.8 & 0.996 & 3.153 & 3.002 (0.030) & 2.999 \\
    $22{,}000$ & 2.2 & 10 & 10 & 3 & 1.000 & 3.148 & 2.998 (0.032) & 2.998 \\
    $22{,}500$ & 2.25 & 10 & 10 & 3 & 1.000 & 3.140 & 2.994 (0.031) & 2.994 \\
    $25{,}000$ & 2.5 & 10 & 10 & 3 & 1.000 & 3.143 & 3.011 (0.028) & 3.011 \\
    $30{,}000$ & 3 & 10 & 10 & 3 & 1.000 & 3.123 & 3.014 (0.027) & 3.014 \\
    \addlinespace[0.45em]
    \multicolumn{9}{@{}l}{$\beta=1/3$, group sizes $(5,48,47)$} \\
    $10{,}000$ & 0.22 & 0 & 0 & 7 & 0.996 & 4.198 & 3.854 (0.050) & 3.837 \\
    $20{,}000$ & 0.43 & 0 & 0 & 7 & 0.996 & 4.017 & 3.847 (0.026) & 3.839 \\
    $25{,}000$ & 0.54 & 0 & 0 & 7 & 0.996 & 3.966 & 3.836 (0.030) & 3.830 \\
    $30{,}000$ & 0.65 & 0 & 0 & 7 & 0.996 & 3.939 & 3.832 (0.021) & 3.825 \\
    $69{,}624$ & 1.5 & 0 & 0 & 7 & 0.996 & 3.824 & 3.779 (0.019) & 3.777 \\
    $74{,}265$ & 1.6 & 0 & 0 & 7 & 0.996 & 3.821 & 3.779 (0.017) & 3.778 \\
    $78{,}907$ & 1.7 & 3 & 3 & 5.8 & 0.997 & 3.815 & 3.775 (0.017) & 3.774 \\
    $81{,}228$ & 1.75 & 3 & 3 & 5.8 & 0.997 & 3.817 & 3.779 (0.017) & 3.777 \\
    $83{,}549$ & 1.8 & 6 & 6 & 4.6 & 0.998 & 3.818 & 3.779 (0.017) & 3.778 \\
    $88{,}190$ & 1.9 & 8 & 8 & 3.8 & 0.999 & 3.817 & 3.780 (0.014) & 3.780 \\
    $92{,}832$ & 2 & 10 & 10 & 3 & 1.000 & 3.817 & 3.782 (0.015) & 3.782 \\
    $102{,}115$ & 2.2 & 10 & 10 & 3 & 1.000 & 3.814 & 3.782 (0.014) & 3.782 \\
    $139{,}248$ & 3 & 10 & 10 & 3 & 1.000 & 3.814 & 3.791 (0.011) & 3.791 \\
    \bottomrule
    \end{tabular}%
  }
\end{table}

\begin{table}[!htbp]
  \centering
  \caption[Recovery and drift estimation in the mean-field model]{Exact recovery and drift estimation for the mean-field model
  with $\Theta_d=\Theta_*/d$, $h=0.1$ and $u=T/d^2$.}
  \label{tab:ou-mean-field}
  \small
  \setlength{\tabcolsep}{10.2pt}
  \renewcommand{\arraystretch}{0.94}
  \resizebox{\linewidth}{!}{%
    \begin{tabular}{@{}rrrrrrrrr@{}}
    \toprule
      & & \multicolumn{2}{c}{Exact} & \multicolumn{2}{c}{Mean}
        & \multicolumn{3}{c}{Drift MSE $\times 10^{7}$} \\
    \cmidrule(lr){3-4}\cmidrule(lr){5-6}\cmidrule(l){7-9}
    $T$ & $u$ & Path & BIC & $\widehat K$ & ARI & Unrestricted & BIC refit (SE) & Oracle \\
    \midrule
    \multicolumn{9}{@{}l}{$d=50$, $R=20$} \\
    $50{,}000$ & 20 & 0 & 0 & 1 & 0.000 & 12.425 & 1573.100 (0.032) & 1.553 \\
    $67{,}500$ & 27 & 0 & 0 & 30.8 & 0.478 & 8.981 & 5.583 (0.447) & 1.513 \\
    $70{,}000$ & 28 & 0 & 0 & 20.4 & 0.705 & 8.553 & 3.675 (0.213) & 1.476 \\
    $72{,}500$ & 29 & 0 & 0 & 18 & 0.755 & 8.311 & 3.260 (0.109) & 1.469 \\
    $75{,}000$ & 30 & 7 & 7 & 12.75 & 0.841 & 8.057 & 2.583 (0.232) & 1.452 \\
    $77{,}500$ & 31 & 17 & 17 & 5.25 & 0.963 & 7.805 & 1.713 (0.189) & 1.442 \\
    $80{,}000$ & 32 & 19 & 19 & 3.75 & 0.988 & 7.595 & 1.523 (0.156) & 1.448 \\
    $85{,}000$ & 34 & 20 & 20 & 3 & 1.000 & 7.175 & 1.386 (0.099) & 1.386 \\
    \addlinespace[0.45em]
    \multicolumn{9}{@{}l}{$d=100$, $R=10$} \\
    $200{,}000$ & 20 & 0 & 0 & 1 & 0.000 & 1.607 & 387.221 (0.009) & 0.278 \\
    $270{,}000$ & 27 & 0 & 0 & 93.4 & 0.083 & 1.170 & 1.093 (0.054) & 0.256 \\
    $280{,}000$ & 28 & 0 & 0 & 67 & 0.417 & 1.122 & 0.760 (0.018) & 0.255 \\
    $290{,}000$ & 29 & 3 & 3 & 41.4 & 0.656 & 1.087 & 0.545 (0.071) & 0.256 \\
    $300{,}000$ & 30 & 10 & 10 & 3 & 1.000 & 1.049 & 0.256 (0.016) & 0.256 \\
    $310{,}000$ & 31 & 10 & 10 & 3 & 1.000 & 1.010 & 0.253 (0.017) & 0.253 \\
    $340{,}000$ & 34 & 10 & 10 & 3 & 1.000 & 0.923 & 0.257 (0.014) & 0.257 \\
    \addlinespace[0.45em]
    \multicolumn{9}{@{}l}{$d=200$, $R=6$} \\
    $800{,}000$ & 20 & 0 & 0 & 1 & 0.000 & 0.234 & 97.690 (0.002) & 0.060 \\
    $1{,}080{,}000$ & 27 & 0 & 0 & 1 & 0.000 & 0.182 & 97.690 (0.002) & 0.062 \\
    $1{,}120{,}000$ & 28 & 0 & 0 & 23.17 & 0.067 & 0.176 & 81.432 (16.259) & 0.062 \\
    $1{,}160{,}000$ & 29 & 0 & 0 & 68 & 0.734 & 0.173 & 0.093 (0.002) & 0.063 \\
    $1{,}200{,}000$ & 30 & 6 & 6 & 3 & 1.000 & 0.169 & 0.063 (0.002) & 0.063 \\
    $1{,}240{,}000$ & 31 & 6 & 6 & 3 & 1.000 & 0.165 & 0.062 (0.002) & 0.062 \\
    $1{,}360{,}000$ & 34 & 6 & 6 & 3 & 1.000 & 0.154 & 0.062 (0.002) & 0.062 \\
    \bottomrule
    \end{tabular}%
  }
\end{table}

\end{document}